\documentclass[12pt,a4paper,twoside,reqno]{amsart}
\title[Large volume heterotic $\rG_2$ system]{Large volume solutions of the heterotic system in dimension seven}

\author[A. Clarke]{Andrew Clarke}
\address{Instituto de Matem\'atica, Universidade Federal do Rio de Janeiro\\
Av. Athos da Silveira Ramos 149, Rio de Janeiro, RJ, 21941-909,
Brazil.}
\email{andrew@im.ufrj.br}
\author[M. Garcia-Fernandez]{Mario Garcia-Fernandez}
\address{Instituto de Ciencias Matem\'aticas (CSIC-UAM-UC3M-UCM)\\ Nicol\'as Cabrera 13--15, Cantoblanco\\ 28049 Madrid, Spain}
\email{mario.garcia@icmat.es}
\author[A. J. Moreno]{Andr\'es J. Moreno}
\address{Universidad Internacional de Catalunya (UIC),  Carrer de la Immaculada, 22, 08017 Barcelona, Spain}
\email{ajmoreno@uic.es}
\author[C. Tipler]{Carl Tipler}
\address{D\'epartement de math\'ematiques,
Universit\'e de Bretagne Occidentale,
6 Av. Victor Le Gorgeu, 29238, Brest Cedex 3, France.
}
\email{carl.tipler@univ-brest.fr}

\thanks{
The first author is partially supported by the grants BRIDGES ANR-FAPESP ANR-21-CE40-0017 and Projeto CAPES - PrInt UFRJ 88887.311615/2018/00. The second  author is partially supported by the Spanish Ministry of Science and Innovation, through the `Severo Ochoa Programme for Centres of Excellence in R\&D' (CEX2023-001347-S), and under grants PID2022-141387NB-C22 and PID2025-174260NB-C21. The third author is partially supported by Fapesp grant [2021/08026-5] and BRIDGES ANR--FAPESP: ANR-21-CE40-0017. 
}

\usepackage{hyperref,url}
\usepackage{amssymb,latexsym}
\usepackage{amsmath,amsthm}
\usepackage[latin1,utf8]{inputenc}
\usepackage{enumerate}
\usepackage[all]{xy} \CompileMatrices
\SelectTips{cm}{12} 
\usepackage{tikz-cd}
\usepackage[backend=biber,maxbibnames=99]{biblatex}
\AtEveryBibitem{
  \clearfield{url}
  \clearfield{urldate}
  \clearfield{doi}
  \clearfield{issn}
}

\usepackage{verbatim} 
\usepackage{wrapfig}
\usepackage{graphicx}
\usepackage{slashed}
\usepackage{multicol}
\usepackage{todonotes}

\usepackage{color}

\theoremstyle{plain}
\newtheorem{theorem}{Theorem}[section]
\newtheorem{lemma}[theorem]{Lemma}
\newtheorem{corollary}[theorem]{Corollary}
\newtheorem{proposition}[theorem]{Proposition}

\newtheorem*{theorem*}{Theorem}
\theoremstyle{definition}
\newtheorem{definition}[theorem]{Definition}
\newtheorem{definition-theorem}[theorem]{Definition-Theorem}
\newtheorem{example}[theorem]{Example}
\newtheorem*{acknowledgements}{Acknowledgements}
\theoremstyle{remark}
\newtheorem{remark}[theorem]{Remark}

\numberwithin{equation}{section} 

\newcommand{\tr}{\operatorname{tr}}
\newcommand{\Id}{\operatorname{Id}}

\newcommand{\curl}{\operatorname{curl}}

\newcommand{\ad}{\operatorname{ad}}

\newcommand{\RR}{{\mathbb R}}

\newcommand{\vol}{\operatorname{vol}}
\newcommand{\Vol}{\operatorname{Vol}}

\newcommand{\lra}[1]{\stackrel{#1}{\longrightarrow}}

\newcommand{\cL}{\mathcal{L}}

\newcommand{\cH}{\mathcal{H}} 

\newcommand{\SU}{\operatorname{SU}}
\newcommand{\Diff}{\operatorname{Diff}}

\renewcommand{\Im}{\operatorname{Im}}

\newcommand{\C}{{\mathbb{C}}}
\newcommand{\R}{{\mathbb{R}}}
\newcommand{\Q}{{\mathbb{Q}}}

\newcommand{\Z}{{\mathbb{Z}}}

\newcommand{\iprod}{\mathbin{\lrcorner}}

\allowdisplaybreaks

\newcommand{\rG}{{\rm G}}

\newcommand{\qandq}{\quad {\text{and}} \quad}

\newcommand{\bfP}{{\mathbf{P}}}
\newcommand{\bfB}{{\mathbf{D}}}
\newcommand{\bfQ}{{\mathbf{Q}}}
\begin{document}

\begin{abstract}
We prove a general existence result for solutions of the heterotic $\rG_2$ system on a compact seven dimensional $\rG_2$-manifold $M$, endowed with an acyclic instanton bundle $(P,\theta)$ satisfying the topological \emph{anomaly cancelation} condition. Our method produces families of solutions of the heterotic $\rG_2$ system, naturally parametrized by an open set in the degree-four de Rham cohomology group $H^4(M,\RR)$, and a \emph{radius parameter} $r > 0$, related to the total volume of the solutions.  The strategy is to deform a torsion-free $\rG_2$-structure $\varphi$, coupled to the instanton $\theta$, to a suitable notion of \emph{heterotic $\rG_2$-monopole}, combined with a rigidity result for large volume  $r \gg 1$. We present a mechanism to control the torsion of our solutions, when the bundle $P$ is given by the fibred product of two instanton bundles with the same Pontryagin class, and Yang-Mills densities concentrated along associative submanifolds. We discuss an explicit example using a pair of Walpuski's $\rG_2$-instantons, on a $\rG_2$-manifold arising from Joyce's generalised Kummer construction.

\end{abstract}

\maketitle

\setlength{\parskip}{5pt}
\setlength{\parindent}{0pt}


\section{Introduction}\label{sec:intro}

The heterotic $\rG_2$ system is a coupled system of partial differential equations, which combines a conformally coclosed $\rG_2$-structure $\varphi$ on a seven-dimensional manifold $M$, with a $\rG_2$-instanton $\theta$ on a principal bundle $P \to M$ with compact structure group $K$. The coupling is produced by the \emph{heterotic Bianchi identity}
\begin{equation}
\label{eq:heteroticBIintro}
    d H_\varphi = \langle F_\theta \wedge F_\theta \rangle,
\end{equation}
related to the Green-Schwarz anomaly cancelation mechanism in string theory. In this physical setup, solutions of the system arise in the study of compactifications to three dimensions and domain wall solutions of the heterotic string \cite{elaossa2017restrictions,de_la_Ossa_2017_moduli_g2,magdalena2020}. The three-form $H_\varphi \in \Omega^3(M)$ in \eqref{eq:heteroticBIintro} corresponds to the torsion of the characteristic connection constructed by Friedrich and Ivanov \cite{friedrich2003parallel_string_theory}, and can be written in terms of the torsion forms of $\varphi$ as
\begin{equation}
\label{eq:Killinghetcompatible0}
H_\varphi := \frac{1}{6}\tau_0\varphi - \tau_1\iprod\psi - \tau_3,
\end{equation}
where $\psi = *_\varphi \varphi$. The four-form $\langle F_\theta \wedge F_\theta \rangle \in \Omega^4(M)$ is calculated using a choice of invariant (possibly indefinite) bilinear form $\langle , \rangle$ on the Lie algebra of the structure group of the instanton bundle, often dependent on a \emph{slope parameter} $\alpha' \in \RR$, and represents a multiple of the \emph{first Pontryagin class} of $P$. 

Despite the renovated mathematical interest on these equations in recent years \cite{SGFLS}, there are currently very few examples of compact solutions with nonzero torsion, these often arising from specific symmetric ansatze \cite{delBarco2026,Clarke_Mario_Tipler_infintesimal_moduli_killing,Fernandez2011,fino2026,Galdeano2024,Ivanov2005,Lotay2022,MRV,dlOG21} (examples of complete non-compact solutions have been obtained in \cite{Alonso2026,Fernandez2015}). This is in contrast with the large number of known compact $\rG_2$-manifolds, that is Riemannian $7$-manifolds whose holonomy group is the compact exceptional Lie group $\rG_2$, constructed over the last thirty years via gluing techniques. Starting with Joyce's original pioneering construction of compact $\rG_2$-manifolds via orbifold resolutions \cite{Joyce1996}, Kovalev \cite{Kovalev2003} and Corti-Haskins-Nordstr\"om-Pacini \cite{AHNP2015,AHNP2013}, and later Crowley-Nordstr\"om \cite{Nordstrom2021}, Karigianis-Joyce \cite{KariJoyce21}, Nordstr\"om \cite{Nordstrom2023}, and Platt \cite{Platt}, managed to increase the amount of known compact examples of $\rG_2$-manifolds by various hundreds of thousands.

In the present work we fill this gap by proving a general existence result for solutions of the heterotic $\rG_2$ system on a compact $\rG_2$-manifold $M$, endowed with a torsion-free $\rG_2$-structure $\varphi_0$ and an acyclic instanton bundle $(P,\theta_0)$. For our result to apply, the bundle must satisfy the topological \emph{heterotic anomaly cancelation} condition
\begin{equation}\label{eq:Anomallycohomintro}
p_1(P) = 0 \in H^4(M,\mathbb{R}),
\end{equation}
corresponding to the vanishing of its first Pontryagin class. Recall here that the pairing $\langle,\rangle$ which we use to calculate $p_1(P)$ may be indefinite, which allows for non-flat instantons in our construction.

To state our main result, we recall next the definition of the system. We say that a triple $(\varphi,\theta,\phi)$, given by a $\rG_2$-structure $\varphi$ on $M$, a connection $\theta$ on $P$, and a \emph{dilaton function} $\phi \in C^\infty(M)$ is a solution of the heterotic $\rG_2$ system if the following equations are satisfied \begin{equation}
\label{eq:heteroticG2intro}
\begin{split}
    F_\theta \wedge \psi 
    & = 0,\\
    d(e^{-4\phi}\psi) & = 0,\\
    dH_\varphi - \langle F_\theta \wedge F_\theta \rangle 
    & = 0,
\end{split}
\end{equation}
where $H_\varphi$ is as in \eqref{eq:Killinghetcompatible0}. Notice that, in particular, any solution of the heterotic $\rG_2$ system \eqref{eq:heteroticG2} has torsion forms $\tau_2 = 0$ and $\tau_1 = d\phi$, with torsion of the characteristic connection given by $H_\varphi$, and constant scalar torsion (see Theorem \ref{th:coupledG2+grav=grf})
$$
\tau_0 \in \RR.
$$

\begin{theorem}\label{thm:existence0}
Let $M$ be a compact seven-dimensional manifold $M$ with $b_1(M) = 0$, endowed with a torsion-free $\rG_2$-structure $\varphi_0$. Let $P$ be a principal $K$-bundle $P$ over $M$ with vanishing first Pontryagin class \eqref{eq:Anomallycohomintro}, endowed with an acyclic $\rG_2$-instanton $\theta_0$ with respect to $\varphi_0$. Then, there exists $r_0 \gg 0$, a small neighborhood $V \subset H^4(M,\mathbb{R})$ of $[\psi_0]$, and a smooth family
$$
]r_0,+\infty[ \times V \ni \kappa = (r,\sigma) \to (\varphi_\kappa,\theta_\kappa,\phi_\kappa)
$$
of solutions of the heterotic $\rG_2$ system
with 
$$
\tau_1(\kappa) = d\phi_\kappa, \qquad [e^{-4\phi_\kappa}\psi_\kappa] = r^{4}\sigma \in H^4(M,\RR).
$$
Moreover, $(\kappa^{-3}\varphi_\kappa,\theta_\kappa,\phi_\kappa)$ converges uniformly to $(\varphi_0,\theta_0,0)$ when $r \to +\infty$ and $\sigma \to [\psi_0]$.
\end{theorem}

Solutions of \eqref{eq:heteroticG2} provide compactifications of ten-dimensional heterotic string theory to three dimensions with $N=1$ supersymmetry, in the supergravity limit (see e.g. \cite{deIaOssa:2019cci}). Supersymmetry constrains the $3$-dimensional geometry $N^{1,2}$ to be Anti de Sitter (AdS$_3$), for $\tau_0 \neq 0$, or Minkowski when $\tau_0 = 0$, and the natural scale for the $3$-dimensional cosmological constant is set by $- \tau_0^2$.  
The solutions obtained in our Theorem \ref{thm:existence0} have been implicitly assumed to exist for more than ten years in the string theory literature \cite{de_la_Ossa_2017_moduli_g2}.

Our strategy to prove Theorem \ref{thm:existence0} is to deform $\varphi_0$, coupled to the instanton $\theta_0$, to a suitable notion of \emph{heterotic $\rG_2$-monopole}, defined explicitly by the system 
\begin{equation}
\label{eq:heteroticG2monopoleintro}
\begin{split}
    F_\theta \wedge \psi + * d_\theta \xi
    & = 0,\\
    d (e^{-4\phi}\psi) & = 0,\\
    dH_\varphi - \langle F_\theta \wedge F_\theta \rangle + dd^*(V^\flat \wedge \varphi) 
    & = 0,
\end{split}
\end{equation}
for a vector field $V \in \Omega^0(TM)$ and a section $\xi \in \Omega^0(\ad P)$. Notice that, in particular, the Bianchi identity is not necessarily satisfied. We will then prove in Proposition \ref{prop:monopolerigidityPCY} a structural result for solutions to these equations, which we apply to show that any solution of \eqref{eq:heteroticG2monopoleintro} is a solution of the heterotic $\rG_2$ system in the large volume limit. Our notion of heterotic $\rG_2$-monopole is motivated by the fact that solutions of the heterotic $\rG_2$ system can be regarded as \emph{higher instantons} \cite{SGFLS}. With this in mind, we make a parallel with the relation between $\rG_2$-monopoles and the deformation theory for $\rG_2$-instantons, which leads naturally to \eqref{eq:heteroticG2monopoleintro}.

Our main theorem can be compared with existence results for the heterotic system in dimension six, also known as the Hull-Strominger system \cite{Hull1986,StromingerSST}. Given a simply connected K\"ahler Calabi-Yau threefold, endowed with a $SU(3)$-instanton bundle satisfying the anomaly cancelation condition, Witten-Witten argued in \cite{WittenWitten} the existence of compact, large-volume solutions of the Hull-Strominger system, via perturbative methods in string theory. This conjectural proposal was made rigorous in the seminal work by Li-Yau on the Hull-Strominger system \cite{LiYau}, and further extended in work of the second author jointly with Andreas \cite{AndreasGF}. Our construction here is partly inspired by the more recent existence result by Collins-Picard-Yau \cite{CPY}, which constructs large-volume solutions with fixed \emph{balanced class}, given by the square of a K\"ahler class.

In Section \ref{sec:examples} we provide a mechanism to control the torsion of the solutions obtained in Theorem \ref{thm:existence0}, when the bundle $P$ is given by the fibre product of two instanton bundles with the same Pontryagin class. For this, we require the Yang-Mills densities to be concentrated on two different cycles of associative submanifolds $C_j$ and $\tilde C_l$ on $(M,\varphi_0)$, satisfying a relation in homology
$$
\sum_j k_j [C_j] - \sum_l n_l [\tilde C_l] = 0 \in H_3(M,\mathbb{Q}),
$$
with $k_j, n_l > 0$. We discuss an explicit example of torsion solutions, produced by Theorem \ref{thm:existence0}, using a pair of Walpuski's $\rG_2$-instantons \cite{Walpuski2013}, on a $\rG_2$-manifold arising from Joyce's generalised Kummer construction \cite{Joyce1996}. We expect that many more explicit examples of this form can be constructed, using recent existence results for $\rG_2$-instantons on compact $\rG_2$-holonomy manifolds (see e.g.~\cite{Menet2021,Platt,SaEarp2015b,Walpuski2013,Walpuski2016}).

Further motivation for our main result in Theorem \ref{thm:existence0} comes from the phenomenon of \emph{instantons for instantons}, first observed in the study of domain wall solutions in heterotic string theory \cite{de_la_Ossa_2017_moduli_g2,elaossa2017restrictions}, and made precise in \cite[Theorem 4.6]{SGFLS}. Roughly, any solution of the heterotic $\rG_2$ system canonically produces a new instanton for the same $\rG_2$-structure in a \emph{higher rank} orthogonal bundle. In particular, our main theorem implies that any degree-four cohomology class $\sigma \in H^4(M,\RR)$ nearby $[\psi_0]$ admits a distinguished coclosed $\rG_2$-structure endowed with a $SO(p,q)$-instanton. 

To state the precise result, consider the family of solutions $(\varphi_\kappa,\theta_\kappa,\phi_\kappa)$ of the heterotic $\rG_2$ system provided by Theorem \ref{thm:existence0}. Consider the orthogonal bundle $(TM \oplus \ad P,\langle,\rangle^0)$, where the (possibly indefinite) metric is defined by
$$
\langle V + \xi , V + \xi \rangle^0_\kappa = g_\kappa(V,V) - \langle \xi,\xi \rangle,
$$
where $\langle\, ,\,\rangle$ is induced by a biinvariant inner product on $\mathfrak{k}$. We define an orthogonal connection on $(TM \oplus \ad P,\langle,\rangle^0_\kappa)$ by
\begin{equation}
\label{eq:connectionDexpkappa}
    D_\kappa=\left(\begin{array}{cc}
    \nabla^{-}_\kappa & \mathbb{F}^{\dagger}_\kappa\\
    -\mathbb{F}_\kappa & d^{\theta_\kappa}
    \end{array}\right),
\end{equation}
where $\nabla^{-}_\kappa$ is the $g_\kappa$-compatible connection with torsion $-H_{\varphi_\kappa}$, the tensor $\mathbb{F}_\kappa$ is a suitable $\operatorname{Hom}(TM,\ad P)$-valued $1$-form (see \eqref{eq:Foperator}) and $\mathbb{F}^{\dagger}_\kappa$ is the corresponding $\langle\cdot,\cdot\rangle^0_\kappa$-adjoint.

\begin{corollary}
\label{cor:coupledG2intro}

Let $(\varphi_\kappa,\theta_\kappa,\phi_\kappa)$ be the family of solutions of the heterotic $\rG_2$ system given by Theorem \ref{thm:existence0}. Then, the orthogonal connection $D_\kappa$ on $(T \oplus \ad P,\langle,\rangle^0_\kappa)$ defined in \eqref{eq:connectionDexpkappa} is a $\rG_2$-instanton with respect to $\varphi_\kappa$, that is,
$$
F_{D_\kappa} \wedge \psi_\kappa = 0.
$$
\end{corollary}

\begin{acknowledgements}

The present work is part of a long term project of the authors, initiated in 2016 during a visit to the Instituto de Matem\'atica Pura e Aplicada (IMPA). 
The  authors wish to thank several institutions, which have hosted their research visits during the course of this project, including UFRJ, ICMAT, Unicamp, UBO, IMPA, the Mathematical Institute of the University of Oxford, and the Institut Camille Jordan at the University of Lyon. The second author wishes to thank Jason Lotay for useful discussions. 
\end{acknowledgements}

\textbf{AI disclosure.} Data sharing and AI or other automated tools were not used during the current study.

\section{The heterotic $\rG_2$ system and heterotic $\rG_2$-monopoles}
\label{sec:heteroticsystem7}

\subsection{Background on $\rG_2$-structures}

Let $M$ be an orientable smooth manifold of dimension $7$. A $\rG_2$-structure on $M$ is a principal sub-bundle of the $GL(7,\RR)$-bundle of frames on $M$ whose structure group is the compact Lie group $\rG_2$. More explicitly, $G_2 \subset GL(7,\RR)$ is the closed subgroup fixing the canonical three-form (we follow the convention in \cite{friedrich_nearly_parallel_g2_structures})
\begin{equation}
\label{eq:standard:g2:app}
    \varphi_0 
    = e^{127} + e^{347} + e^{567} + e^{135} - e^{146} - e^{236} - e^{245} \in \Lambda^3 (\RR^7)^*.
\end{equation}
and a $\rG_2$-structure on $M$ is equivalent to a 3-form $\varphi\in \Omega^3$ pointwise equivalent to $\varphi_0$. The space of $\rG_2$-structures on $M$ is denoted by $\Omega^3_+$. A $\rG_2$-structure on $M$ exists if and only if $M$ is spin~\cite{Gray1969}, and in this case it determines an orientation and a Riemannian metric on $M$, via
\begin{equation}
    g_\varphi(X,Y) = \frac{1}{6\vol_\varphi}i_X\varphi \wedge i_Y\varphi \wedge \varphi,
\end{equation}
where $X$ and $Y$ are vector fields on $M$, and $\vol_\varphi$ is the induced volume form of $M$. We denote its Hodge dual under $\ast=\ast_\varphi$ by
$$
\psi := * \varphi \in \Omega^4.
$$
The pointwise model of $\psi$ is:
\begin{align}
    \psi_0 &= 
    \label{eq:standard:g2:psi}
    e^{3456} + e^{1256} + e^{1234} - e^{2467} + e^{2357} + e^{1457} + e^{1367} \in \Lambda^4 (\RR^7)^*.
\end{align}
In the sequel, we use the Hodge norm on differential forms $\beta \in \Omega^k$, given by
$$
|\beta|^2 \operatorname{Vol}_g = \beta \wedge * \beta = \frac{1}{k!}\sum_{i_1 \ldots i_k = 1}^7 \beta_{i_1 \ldots i_k}\beta^{i_1 \ldots i_k}.
$$
With our conventions, we have $|\varphi|^2 = |\psi|^2 = 7$.

Following \cite{Karigiannis2008_flowsI}, on a 7-manifold $M^7$ with $\rG_2$-structure $\varphi$, the spaces of differential forms $\Omega^k$ decompose orthogonally into irreducible $\rG_2$-representations as follows, where the $l$ in $\Omega^k_l$ denotes the rank of the subbundle in question. The spaces of 0-forms and 1-forms are irreducible, while the space of $2$-forms decomposes as
    $$
    \Omega^2 = \Omega^2_7 \oplus \Omega^2_{14},
    $$ 
where
 \begin{align}
        \Omega^2_7 &= \{X \iprod \varphi : X \in TM\} 
                  = \{\beta \in \Omega^2 : (\beta \iprod \varphi) \iprod \varphi = 6\beta\}= \{\beta \in \Omega^2 : \beta \iprod \psi = 2\beta\}
        \\
        \Omega^2_{14} &= \{\beta \in \Omega^2 : \beta \wedge \psi = 0\} 
                   = \{\beta \in \Omega^2 : \beta \iprod \varphi = 0\} 
                   = \{\beta \in \Omega^2 : \beta \iprod \psi = -\beta\}.
    \end{align}
    
Furthermore, we have the projection formulas for these spaces
    \begin{align}
        \pi_7(\beta) &= \frac{1}{6} (\beta \iprod \varphi) \iprod \varphi = \frac{1}{3} (\beta + \beta \iprod \psi), \quad
        \pi_{14}(\beta) = \frac{1}{3} (2\beta - \beta \iprod \psi).
\end{align}

The space of three-forms decomposes as
$$
\Omega^3(M) = \Omega^3_1 \oplus \Omega^3_{7} \oplus \Omega^3_{27} \cong \Omega^0 \oplus \Omega^1 \oplus S^2_0(\mathbb{R}^7),
$$
where
\begin{align*}
        \Omega^3_1 &= \{f\varphi : f \in C^\infty(M)\},
        \\ 
        \Omega^3_7 &= \{X \iprod \psi : X \in \Omega^1\}, \\
        \Omega^3_{27} &= \{\gamma \in \Omega^3 : \gamma \wedge \varphi = 0, \gamma \wedge \psi = 0\}=\{         \iota(h)\in \Omega^3 : h^t=h \ \ \tr(h)=0\},
\end{align*}
where $\iota(h)_{abc}=h_{ap}\varphi_{pbc}+h_{bp}\varphi_{apc}+h_{cp}\varphi_{abp}$. Finally, for $4 \leq k \leq 7$, the space $\Omega^k$ breaks into irreducible components using the isomorphism induced by the Hodge star operator $* \colon \Omega^k\cong \Omega^{7-k}$, as follows:
\[
\Omega^4 = \Omega^4_1 \oplus \Omega^4_7 \oplus \Omega^4_{27}, \qquad 
\Omega^5 = \Omega^5_7 \oplus \Omega^5_{14}.
\]


As first observed in \cite{cabrera_classification_g2_structures}, $\rG_2$-structures  are classified by their torsion forms, cf.~\cite[Theorem 2.23]{Karigiannis2008_flowsI}.

\begin{lemma}[\cite{cabrera_classification_g2_structures}]\label{lem:torsion}
    Let $(M^7,\varphi)$ be a  seven-dimensional manifold with $\rG_2$-structure $\varphi$. Then there are unique differential forms $\tau_0\in \Omega^0$, $\tau_1\in \Omega^1$, $\tau_2\in \Omega^2_{14}$ and $\tau_3\in \Omega^3_{27}$, called the torsion forms of $\varphi$, satisfying
    \begin{align}
    \label{eq:d:varphi}
        d\varphi&=
        \tau_0\psi+3\tau_1\wedge \varphi + *\tau_3,
        \\
        d\psi&= 4\tau_1\wedge \psi+\tau_2\wedge \varphi.
    \end{align}
\end{lemma}

A $\rG_2$-structure is called \emph{integrable} when $\tau_2=0$. They play a distinguished role, as they admit compatible connections with totally skew-symmetric torsion.  

\begin{proposition}[\cite{friedrich2003parallel_string_theory}]
\label{prop:FIG2}
    Let $(M^7,\varphi)$ be a 7-manifold endowed with $\rG_2$-structure $\varphi$. Then, there exists an affine connection $\nabla$ on $T$ with   totally skew-symmetric torsion preserving $\varphi$, that is, $\nabla \varphi = 0$, if and only if $\tau_2=0$. In this case, we say $\varphi$ is integrable, and the connection $\nabla$ is unique and given by
\begin{equation}
\label{eq: unique conn and tor}
    \nabla = \nabla^g + \frac{1}{2}g^{-1}H_\varphi, \qquad 
    H_\varphi = \frac{1}{6}\tau_0\varphi - \tau_1\iprod\psi - \tau_3,
\end{equation}
where $\nabla^g$ is the Levi-Civita connection of $g = g_\varphi$ and $H_\varphi \in \Omega^3$ is the torsion of $\nabla$. The connection $\nabla$ is called the \emph{characteristic connection} of $\varphi$. 
\end{proposition}

For later use, following \cite{GFMSP,ivanov2023riemannian_G2} we recall key identities for the $1+7$ components of $dH_\varphi$.

\begin{lemma}[\cite{GFMSP,ivanov2023riemannian_G2}]\label{lem:Lich1G2}
Let $\varphi$ be an integrable $\rG_2$-structure. Taking $H = H_\varphi$, one has
\begin{gather}
\label{eq:LichGravitino7system}
\begin{split}
- \frac{7}{12} d\tau_0 \wedge  \varphi  & = \pi_7 dH,\\
\frac{49}{36}\tau_0^2 & = \mathcal{S}^+_0 - \langle dH,\psi\rangle.
\end{split}
\end{gather}
where $\mathcal{S}^+_0$ is the generalized scalar curvature of $\varphi$, defined by
$$
\mathcal{S}^+_0 = R_g-\frac{1}{2}|H|^2 - 8 d^* \tau_1 - 16\left|\tau_1\right|^2.
$$
\end{lemma}

\subsection{The heterotic $\rG_2$ system}\label{sec:heteroticG2def}

Let $M^7$ be an oriented spin manifold and $K$ be a compact Lie group with Lie algebra  $\mathfrak{k}$. We endow $\mathfrak{k}$ with a non-degenerate symmetric bilinear form
\begin{equation}\label{eq:pairing}
\langle , \rangle \colon \mathfrak{k} \otimes \mathfrak{k} \to \RR  
\end{equation}
invariant under the adjoint action of $K$ on $\mathfrak{k}$. In the present work, we do not make any assumption on the signature of \eqref{eq:pairing}, which can be arbitrary. Let $P$ be a principal $K$-bundle over $M$. Via Chern-Weil theory, \eqref{eq:pairing} determines a degree-four class 
$$
p_1(P) := [\langle F_\theta \wedge F_\theta \rangle ] \in H^4(M,\mathbb{R}),
$$
which we call the \emph{first Pontryagin class} of $P$. Here, $\theta$ is a choice of principal connection on $P$, with curvature $F_\theta \in \Omega^2(\ad P)$. In the sequel, we will assume that the first Pontryagin class of $P$ vanishes
$$
p_1(P) = 0 \in H^4(M,\mathbb{R}).
$$

\begin{definition}
\label{def:heteroticG2}
Let $\lambda \in \RR$ be a real constant. We say that a pair $(\varphi,\theta)$, given by a $\rG_2$-structure $\varphi$ on $M$ and a connection $\theta$ on $P$, is a solution of the heterotic $\rG_2$ system with parameter $\lambda \in \RR$ if the following equations are satisfied \begin{equation}
\label{eq:heteroticG2}
\begin{split}
    F_\theta \wedge \psi 
    & = 0,\\
    d \varphi 
    & = \frac{12}{7}\lambda \psi + 3 \tau_1 \wedge \varphi + *\tau_3,\\
    d \psi & = 4 \tau_1 \wedge \psi,\\
    dH_\varphi - \langle F_\theta \wedge F_\theta \rangle 
    & = 0,
\end{split}
\end{equation}
where
\begin{equation}
\label{eq:Killinghetcompatible}
H_\varphi := \frac{1}{6}\tau_0\varphi - \tau_1\iprod\psi - \tau_3.
\end{equation}
\end{definition}

\begin{remark}\label{rem:anomalyeq}
The last equation in \eqref{eq:heteroticG2} implies that, necessarily, $p_1(P)= 0$. Assuming this, given a choice of connection $\theta_0$ on $P$, we can find a three-form $H_0 \in \Omega^3$ solving the \emph{(heterotic) Bianchi identity}
\begin{equation}\label{eq:Bianchireal}
dH_0 - \langle F_{\theta_0} \wedge F_{\theta_0} \rangle = 0.
\end{equation}
It is then often useful to consider the stronger anomaly cancellation equation
$$
H = H_0 + 2 \langle a \wedge F_{\theta_0} \rangle + \langle a \wedge d^{\theta_0}a \rangle + \tfrac{1}{3} \langle a \wedge [a \wedge a] \rangle + db,
$$
for $b \in \Omega^2$, where $a = \theta - \theta_0 \in \Omega^1(\ad P)$. This refinement of the last equation is physically more meaningful, as it uncovers the $b$-field degree of freedom of the theory, and it is furthermore natural when the  system \eqref{eq:heteroticG2} is considered in the setup of generalized geometry (see e.g. \cite{Clarke_Mario_Tipler_infintesimal_moduli_killing,SGFLS}). 
\end{remark}

Notice that, in particular, any solution of the heterotic $\rG_2$ system \eqref{eq:heteroticG2} has $\tau_2 = 0$, with torsion of the characteristic connection given by $H_\varphi$, and constant scalar torsion class, determined by
$$
\lambda=\frac{7}{12}\tau_0.
$$
In the present work we are mainly interested in the case when the torsion component $\tau_1\in\Omega^1$ is exact, that is,
$$
\tau_1 = d\phi,
$$
for a smooth function $\phi$ called the \emph{dilaton}, as originally considered in the physics literature (see Remark \ref{rem:physics system}). In this situation, solutions of \eqref{eq:heteroticG2} provide compactifications of ten-dimensional heterotic string theory to three dimensions with $N=1$ supersymmetry, in the supergravity limit. Supersymmetry constrains the $3$-dimensional geometry to be Anti de Sitter (AdS$_3$), for $\lambda \neq 0$, or Minkowski when $\lambda = 0$, and the natural scale for the $3$-dimensional cosmological constant is set by $- \lambda^2$.

An observation made in \cite[Theorem 4.9]{SGFLS}, is that a weaker set of equations, given by the first, third, and fourth equations in \eqref{eq:heteroticG2}, imply a full solution of the heterotic $\rG_2$ system for a specific value of the parameter $\lambda$. This will be key for our method  to construct large volume solutions of the heterotic $\rG_2$ system. To state the result, we recall the definition of the \emph{generalized scalar curvature} of a pair $(\varphi,\theta)$, with $\varphi$ integrable:
\begin{equation}\label{eq:GenscalarG2}
\mathcal{S}^+ = R_g-\frac{1}{2}|H_\varphi|^2 + |F_\theta|^2 - 8 d^* \tau_1 - 16\left|\tau_1\right|^2 \in C^\infty(M).
\end{equation}
This quantity plays an important role in the theory of generalized Ricci flow, being closely related to the volume density of the generalized Perelman energy functional \cite{MarioGarcia_Jeffrey2020}.  Note that the summand $|F_\theta|^2$ in \eqref{eq:GenscalarG2} is computed using the bilinear form \eqref{eq:pairing}, via
$$
|F_\theta|^2 \operatorname{Vol}_g = \left\langle F_\theta \wedge * F_\theta \right\rangle, 
$$
and hence it might not be non-negative  as a function on $M$. 

\begin{theorem}[\cite{SGFLS}]
\label{th:coupledG2+grav=grf}
Let $(\varphi,\theta)$ be a solution of the system
\begin{equation} 
\label{eq:heteroticG2redux}
\begin{split}
    F_\theta \wedge \psi 
    & = 0,\\
    d \psi & = 4 \tau_1 \wedge \psi,\\
    dH - \langle F_\theta \wedge F_\theta \rangle 
    & = 0,
\end{split}
\end{equation}
where $H = H_\varphi$ is as in \eqref{eq:Killinghetcompatible}. Then, $\tau_0$ is constant and $(\varphi,\theta)$ is a solution of the heterotic $\rG_2$ system \eqref{eq:heteroticG2} with parameter $\lambda = \frac{7}{12}\tau_0$. Furthermore
\begin{equation*}
\begin{split}
\mathcal{S}^+ = |H|^2 - |F_\theta|^2 - 4d^*\tau_1 - 16|\tau_1|^2 & = 4 \lambda^2 = \frac{49}{36} \tau_0^2.
\end{split}
\end{equation*}

\end{theorem}

\begin{remark}
The previous result implies that, for a solution of the heterotic $\rG_2$ system \eqref{eq:heteroticG2}, the generalized scalar curvature $\mathcal{S}^+$ is non-negative. In the context of string theory, ten-dimensional heterotic string theory is compactified on $M$ to a $10-n$-dimensional Lorentzian manifold $N$, and $-4\lambda^2$ is the constant scalar curvature on this manifold. This implies the vanishing of the overall ten-dimensional scalar curvature on $N \times M$, satisfying the corresponding equation of motion for the \emph{dilaton field}.
\end{remark}

\begin{remark}
 \label{rem:physics system}
In physics literature (see e.g. \cite{deIaOssa:2019cci}), the principal bundle $P$ is taken to be the fibre product $P_M\times_M P_G$ of the principal spin bundle $P_M$ of $(M,g)$ by a principal $G$-bundle $P_G$ over $M$, with a compact semisimple Lie group $G$. The pairing $\langle,\rangle$ is taken to be
\begin{equation}
\label{eq:pairingc}
  \langle,\rangle = \frac{\alpha'}{4}(\tr_\mathfrak{g} - \tr_{\mathfrak{spin}}),
\end{equation}
for a positive constant $\alpha'$, often called the \emph{slope parameter}, a fundamental constant that determines the natural length scale and tension of a string. Here, $\tr_\mathfrak{g}$ denotes the Killing form on $\mathfrak{g}$ while $\tr_{\mathfrak{spin}}$ denotes the Killing form on $\mathfrak{spin}(7)$.
In this situation, the topological constraint for the Bianchi identity is 
$$
p_1(P_M) = p_1(P_G).
$$
The connection $\theta$ is then a product connection $\theta = \tilde \nabla \times A$, with $\tilde \nabla$ the lift to the spin bundle of a metric connection on $TM$. This imposes a further coupling on the equations, which we ignore in the present work, following \cite{SGFLS}. A natural class of examples with this ansatz are the \emph{standard embedding solutions}, where $\varphi$ is torsion-free, $\phi$ is constant, and $\tilde \nabla = A$ is the Levi-Civita connection of $g_\varphi
$.
\end{remark}

\subsection{Generalized Ricci flat metrics and coupled instantons}

Further mathematical motivation for the equations \eqref{eq:heteroticG2} comes from generalized geometry. In this setup, solutions of \eqref{eq:heteroticG2} can be regarded as steady generalized Ricci solitons on a Courant algebroid of string type \cite{SGFLS}. For completeness, we summarise below the relevant result, since it is the key fact which leads to Theorem \ref{th:coupledG2+grav=grf}. We use the notation
$$
H^2(X,Y) = \sum_{i,j=1}^7H(X,v_i,v_j)H(Y,v_i,v_j) , \qquad F_\theta^2(X,Y) = \sum_{j=1}^7\langle F_\theta(X,v_j), F_\theta(Y,v_j) \rangle
$$
for any pair of vector fields $X,Y \in \Omega^0(T)$ on $M$, where $\{v_j\}$ is a local orthonormal frame for $g$.

\begin{proposition}[\cite{SGFLS}]
\label{prop:KesqRicciflat}
Let $(\varphi,\theta)$ be a solution of the heterotic $\rG_2$ system \eqref{eq:heteroticG2}.  Then, the tuple $(g,H,\theta,4\tau_1)$, where $g = g_\varphi$ is the Riemannian metric determined by $\varphi$ and $H = H_\varphi$ is the torsion of the characteristic connection \eqref{eq:Killinghetcompatible}, satisfies the generalized Ricci flat equations, that is,
\begin{equation}
\label{eq:Ric+expG2=0}
\begin{split}
    \operatorname{Rc} - \frac{1}{4}H^2 + F_\theta^2 + 2 L_{\tau_1^\sharp}g & = 0,\\
    d^*H - 4d \tau_1 + 4 i_{\tau_1^\sharp} H & = 0,\\
    d_\theta^*F_\theta - *(F_\theta\wedge *H) + 4 i_{\tau_1^\sharp} F_\theta & = 0,
\end{split}
\end{equation}
\end{proposition}

\begin{remark}\label{rem:traceGRic}
Note that, taking trace in the first equation, the system \eqref{eq:Ric+expG2=0} implies the scalar constraint
$$
R_g - \frac{3}{2}|H|^2 + 2|F_\theta|^2 - 4d^*\tau_1  = 0.
$$
\end{remark}

In the special case that $\tau_1 = d\phi$, for a smooth function $\phi$, the equations \eqref{eq:Ric+expG2=0} correspond to the heterotic supergravity equations of motion in the mathematical physics literature \cite{SGFLS} (see also~\cite{MarioGarcia2014,GMthesis2024}). This suggests that there are distinguished solutions of \eqref{eq:heteroticG2} with exact (or even closed) one-form $\tau_1$, and this will be the case of main focus in the present work.

As observed in \cite{SGFLS}, inspired by previous work in the physics literature \cite{elaossa2017restrictions,de_la_Ossa_2017_moduli_g2}, solutions of the heterotic $\rG_2$ system lead to the existence of \emph{coupled instantons} for the same $\rG_2$-structure. This will be used for the application of our main result, in Corollary \ref{cor:coupledG2}, and hence we briefly explain next the basic idea.

Given a pair $(\varphi,\theta)$ as above, consider the orthogonal bundle $(T \oplus \ad P,\langle,\rangle^0)$, where $T = TM$ and the (possibly indefinite) metric is defined by
$$
\langle X + r , X + r \rangle^0 = g(X,X) - \langle r,r \rangle.
$$
We define an orthogonal connection on $(T \oplus \ad P,\langle,\rangle^0)$ by
\begin{equation}
\label{eq:connectionDexp}
    D=\left(\begin{array}{cc}
    \nabla^{-} & \mathbb{F}^{\dagger}\\
    -\mathbb{F} & d^{\theta}
    \end{array}\right).
\end{equation}
Here, $\nabla^-$ is the connection on $T$ with skew-symmetric torsion $-H$, compatible with $g$, defined by
\begin{equation}\label{eq:nabla-}
\nabla^- = \nabla^g - \frac12g^{-1}H,
\end{equation}
that is, the metric connection with opposite torsion to the characteristic connection of $\varphi$. The off-diagonal terms in \eqref{eq:connectionDexp} are $\mathbb{F} \in \Omega^1(\operatorname{Hom}(T,\ad P))$, the $\operatorname{Hom}(T,\ad P)$-valued $1$-form
\begin{equation}\label{eq:Foperator}
(i_X\mathbb{F})(Y) := F_\theta(X,Y)
\end{equation}
and $\mathbb{F}^{\dagger} \in \Omega^1(\operatorname{Hom}(\ad P,T))$, the corresponding $\langle\cdot,\cdot\rangle^0$-adjoint
$$
(i_X \mathbb{F}^{\dagger})(r) = - g^{-1} \langle i_X F_\theta,r \rangle^0.
$$
The proof of the following result is a direct consequence of \cite[Theorem 4.6]{SGFLS}.

\begin{theorem}[\cite{SGFLS}]
\label{theorem:problem1}
Let $(\varphi,\theta)$ be a solution of the heterotic $\rG_2$ system \eqref{eq:heteroticG2}.  Then, the orthogonal connection $D$ on $(T \oplus \ad P,\langle,\rangle^0)$ defined in \eqref{eq:connectionDexp} is a  $\rG_2$-instanton with respect to $\varphi$, i.e.
$$
F_D \wedge \psi = 0.
$$
\end{theorem}

\subsection{Heterotic $\rG_2$-monopoles}

In this section we introduce a weak version of the equations \eqref{eq:heteroticG2}, the \emph{heterotic $\rG_2$-monopole system}, where, in particular, the Bianchi identity is not necessarily satisfied. We will then prove a structural lemma for solutions to these equations, which we will apply to force rigidity in the large volume limit.

\begin{definition}
\label{def:heteroticG2monopole}
We say that a tuple $(\varphi,\theta,\phi)$, given by a $\rG_2$-structure $\varphi$ on $M$, a connection $\theta$ on $P$, and a smooth function $\phi \in C^\infty(M)$, (the \emph{dilaton}) is a solution of the \emph{heterotic $\rG_2$-monopole system} if there exists a vector field $V \in \Omega^0(TM)$ and a section $\xi \in \Omega^0(\ad P)$ such that the following equations are satisfied 
\begin{equation}
\label{eq:heteroticG2monopole}
\begin{split}
    F_\theta \wedge \psi + * d_\theta \xi
    & = 0,\\
    d (e^{-4\phi}\psi) & = 0,\\
    dH_\varphi - \langle F_\theta \wedge F_\theta \rangle + dd^*(V^\flat \wedge \varphi) 
    & = 0,
\end{split}
\end{equation}
where $H_\varphi$ is as in \eqref{eq:Killinghetcompatible}. Solutions of the system \eqref{eq:heteroticG2monopole} will be called \emph{heterotic $\rG_2$-monopoles}.
\end{definition}

Taking inspiration from \cite[Corollary 1]{Oliveira2014}, we first prove a rigidity result for $\rG_2$-monopoles on compact manifolds endowed with a coclosed $\rG_2$ structure, that is, solutions of the first and second equations in \eqref{eq:heteroticG2monopole}.

\begin{lemma}\label{lm:G2-monopole}
Let $M$ be a compact $7$-manifold with $\rG_2$-structure $\varphi$ and $\theta$ a connection on $P \to M$. Assume that $d(e^{-4\phi}\psi) =0$
and that $\theta$ is a $\rG_2$-monopole for $\varphi$, that is, there exists $\xi\in\Omega^0(\ad P)$ such that  
\begin{equation}\label{eq: G2_monopole_eq}
F_\theta\wedge\psi+*d_\theta\xi=0.
\end{equation}
Then, $d_\theta\xi = 0$ and therefore $\theta$ is a $\rG_2$-instanton.
\end{lemma}

\begin{proof}
    Suppose that $(\theta,\xi)$ satisfies \eqref{eq: G2_monopole_eq}. By the Bianchi identity and $d\psi=4d\phi\wedge\psi$, we get 
    $$
      0 = -4d\phi\wedge*d_\theta\xi+d_\theta*d_\theta\xi,
    $$
    or equivalently, $d_\theta^*d_\theta\xi-4d\phi\lrcorner d_\theta\xi=0$. Now, consider the metric $\tilde{g}=e^{8\phi/5}g$, then we obtain $d_\theta^{\tilde{*}}d_\theta\xi=0$.
Hence, by integration by parts
$$    \int_M|d_\theta\xi|^2_{0,\tilde{g}}\vol_{\tilde{g}}:= \int_M\langle d_\theta\xi\wedge \tilde{*} d_\theta\xi\rangle_0 = \int_M\langle d_\theta^{\tilde{*}}d_\theta\xi,\xi\rangle_0\vol_{\tilde{g}}=0,
$$
where $\langle,\rangle_0$ is any choice of positive definite invariant bilinear form on the Lie algebra $\mathfrak{k}$. 
\end{proof}

We finish this section with a key structural lemma for heterotic $\rG_2$-monopoles, which we will apply in the proof of our main result. Given a $\rG_2$-structure $\varphi$, we define operators
\begin{align*}
\mathbf{P}_\varphi \colon \Omega^0(TM) \to d \Omega^3 \colon V \mapsto d(V \lrcorner \psi), \qquad \mathbf{Q}_\varphi \colon d \Omega^3 \to d \Omega^1 \colon \rho \mapsto d*(\varphi \wedge * \rho).
\end{align*}

\begin{proposition}
\label{prop:monopolerigidityPCY}
Let $(\varphi,\theta,\phi,V,\xi)$ be a heterotic $\rG_2$-monopole on a compact manifold $M$. Then $V$ is in the kernel of the linear differential operator 
$$
\mathbb{T}_\varphi \colon \Omega^0(TM) \to d\Omega^1 \colon W \mapsto    \mathbf{Q}_\varphi(d*\mathbf{P}_\varphi(W)).
$$
\end{proposition}

\begin{proof}
Applying Lemma \ref{lm:G2-monopole}, it follows from the first two equations in \eqref{eq:heteroticG2monopole} that $\theta$ is a $\rG_2$-instanton for $\psi$. Furthermore, the second equation in \eqref{eq:heteroticG2monopole} implies $\tau_2 = 0$ and $\tau_1 = d\phi$. Hence, $\varphi$ is integrable and from the third equation in \eqref{eq:heteroticG2monopole} and Lemma \ref{lem:Lich1G2}, we obtain
$$
- \frac{7}{12} d\tau_0 \wedge  \varphi = \pi_7 dH = - \pi_7dd^*(V^\flat \wedge \varphi),
$$
where we have used that $\pi_7 \langle F_\theta \wedge F_\theta \rangle = 0$, since $\theta$ is a $\rG_2$-instanton (see e.g. \cite{Bryant2003,SGFLS}). From this
\begin{align*}
\frac{7}{12} d\tau_0 & = \frac{1}{4}*(\varphi \wedge *(dd^*(V^\flat \wedge \varphi)))\\
& = - \frac{1}{4}*(\varphi \wedge d^* d(V \lrcorner \psi))\\
& = - \frac{1}{4}*(\varphi \wedge d^* \mathbf{P}_\varphi(V)).
\end{align*}
Taking now exterior differential in this expression, we obtain
$$
\mathbf{Q}_\varphi(d*\mathbf{P}_\varphi(V)) = 0.
$$
\end{proof}

\section{Linear theory at large volume}\label{sec:linear}

\subsection{$\rG_2$-monopoles and the deformation theory of $\rG_2$-instantons}\label{sec:defmonopole}

In this section we understand the linearization of the heterotic $\rG_2$ system \eqref{eq:heteroticG2monopole} at a \emph{large volume solution}, that is, when we formally take the pairing $\langle,\rangle$ to vanish. It will be key for our main result to make a parallel with the linear theory for the $\rG_2$-monopole equation 
\begin{equation}\label{eq:G2monopole}
F_\theta\wedge\psi+*d_\theta\xi=0,
\end{equation}
as considered in Lemma \ref{lm:G2-monopole}. We start by describing how these equations arise naturally from the deformation theory of $\rG_2$-instantons.

Let $M^7$ be a compact, oriented, spin manifold, endowed with a coclosed $\rG_2$-structure $\tilde \varphi$. Let $K$ be a compact Lie group with Lie algebra  $\mathfrak{k}$. Let $P$ be a principal $K$-bundle over $M$. The natural deformation complex for a $\rG_2$-instanton, that is, a principal connection $\theta$ satisfying $F_\theta \wedge \tilde \psi = 0$, is given by the elliptic complex (see \cite{Walpuski2013}) 
\begin{equation}\label{eq:Icomplex}
(I^*) \qquad 0 \lra{} \Omega^0(\ad P) \lra{d_\theta} \Omega^1(\ad P) \lra{\tilde \psi \wedge d_\theta} \Omega^6(\ad P) \lra{d_\theta} \Omega^7(\ad P) \lra{} 0
\end{equation}
Note that the coclosed condition $d \tilde \psi = 0$ is necessary for the previous sequence to be a complex at $\Omega^6(\ad P)$. Unlike in four dimensions, the linearization of the $\rG_2$-instanton equation supplemented with the Coulomb gauge $d_\theta^{\tilde *} a = 0$ is not elliptic, and to cure this fact one \emph{folds the complex} \eqref{eq:Icomplex} into
\begin{equation}\label{eq:Icomplexfold}
I^3 \oplus I^1 \cong \Omega^0(\ad P) \oplus \Omega^1(\ad P) \lra{\mathbf{I}} I^0 \oplus I^2 \cong \Omega^0(\ad P) \oplus \Omega^1(\ad P),
\end{equation}
where we identify $\Omega^{7-k}(\ad P) \cong \Omega^k(\ad P)$ via the Hodge star operator, and
\begin{equation}\label{eq:Ioperator}
\mathbf{I}(\dot{\xi},\dot{a})=\left(\begin{array}{cc}
0 & d_\theta^{\tilde *}\\
d_\theta &  \tilde \ast(\tilde \psi \wedge d_\theta )
\end{array}\right)\left(\begin{array}{c}
     \dot{\xi}  \\
     \dot{a}
\end{array}\right).
\end{equation}
This is a self-adjoint elliptic operator, which appears as the linearisation of the $\rG_2$-monopole equation \eqref{eq:G2monopole} supplemented with the Coulomb gauge, and therefore controls the deformation theory of the $\rG_2$-instanton $\theta$ by Lemma \ref{lm:G2-monopole}. Consider the cohomology of the complex \eqref{eq:Icomplex}, which by standard Hodge theory can be identified with
\begin{align*}
    \cH^0_{\theta}=&\{\xi\in \Omega^0(\ad P): \quad d_{\theta}\xi=0\}\\
    \cH^1_{\theta}=&\{a\in \Omega^1(\ad P): \quad d_{\theta}a\wedge \tilde \psi=0 \qandq d^{\tilde *}_{\theta}a=0\},\\
      \cH^2_{\theta}=&\{\beta \in \Omega^6(\ad P): \quad d_{\theta} \beta = 0 \qandq (\tilde \psi \wedge d_{\theta})^{\tilde *} \beta =  0 \},\\
        \cH^3_{\theta}=&\{\tilde * \xi \in \Omega^7(\ad P): \quad d^{\tilde *}_{\theta}(\tilde * \xi)=0\},
\end{align*}
where $\cH^0_{\theta}$ is called \emph{the space of infinitesimal automorphisms}, $\cH^1_{\theta}$ is called \emph{the space of infinitesimal deformations}, and $\cH^2_{\theta}$ is called \emph{the space of infinitesimal obstructions}. Note that there are natural isomorphisms $\cH^0_{\theta} \cong \cH^3_{\theta}$ and $\cH^1_{\theta} \cong \cH^2_{\theta}$, induced by the Hodge star operator $\tilde{*}$. 

\begin{definition}
A $\rG_2$-instanton $\theta$ is called \emph{irreducible} if $\cH^0_{\theta}=0$ and \emph{rigid/unobstructed} if $\cH^1_{\theta}=0$. Also, $\theta$ is called \emph{acyclic} if it is irreducible and rigid/unobstructed.
\end{definition}

The next result shows that the operator \eqref{eq:Ioperator} is invertible precisely when the cohomology of the complex \eqref{eq:Icomplex} vanishes. More explicitly, $\mathbf{I}$ has kernel isomorphic to $\cH^3_{\theta} \oplus \cH^1_{\theta}$, while the cokernel is $\cH^0_{\theta} \oplus \cH^2_{\theta}$. This allows, for instance, to deform a rigid/unobstructed $\rG_2$-instanton along with a deformation of the underlying coclosed $\rG_2$-structure (see \cite[Proposition 2.17]{Walpuski2012a}).

\begin{corollary}[\cite{Walpuski2013}]\label{lem:Walp}
    The operator \eqref{eq:Ioperator} is an isomorphism if and only if $\theta_0$ is acyclic.
\end{corollary}

\subsection{Large volume deformation complex}\label{sec:largevolume7dcomplex}

Our main development in this section is motivated by the fact that solutions of the heterotic $\rG_2$ system can be regarded as \emph{higher instantons} \cite{SGFLS}. With this in mind, and building on the previous section, it is natural to expect a relation between heterotic $\rG_2$-monopoles and the deformation theory for the heterotic $\rG_2$ system \eqref{eq:heteroticG2}. For simplicity, we will restrict our analysis of the deformation complex to compact \emph{large volume solutions} of the heterotic $\rG_2$ system, where we formally take the pairing $\langle,\rangle$ to vanish (see Section \ref{sec:largevolume7dmain}).

Suppose that $M$ is a compact seven dimensional manifold endowed with a torsion-free $\rG_2$-structure $\varphi_0$. Let $K$ be a compact Lie group and let $P$ be a principal $K$-bundle over $M$. Let $\theta_0$ be a $\rG_2$-instanton on $P\rightarrow (M,\varphi_0)$. We consider next the deformation theory for the \emph{large volume heterotic $\rG_2$ system} (cf. Theorem \ref{th:coupledG2+grav=grf})
\begin{equation}
\label{eq:heteroticG2epsilonlarge}
\begin{split}
    F_\theta \wedge \psi
    & = 0,\\
    d (e^{-4\phi}\psi) & = 0,\\
    dH_\varphi
    & = 0,
\end{split}
\end{equation}
around the solution $\mathbf{0} =(0,\varphi_0,\theta_0)$. Motivation for this system will be given in Section \ref{sec:largevolume7dmain}. To introduce our complex, we will use infinitesimal deformation parameters $(\dot \phi,\dot \chi,\dot a)$, where
$$
e^{-4\phi}\psi = \psi_0 + \chi, \qquad \theta = \theta_0 + a.
$$
Note that we have the following relations between the different parameters
\begin{align}\label{eq:parameters0}
\dot \varphi = J^{-1}*_0 \dot \psi, \qquad 
\dot\psi  =\dot \chi + 4\dot \phi \psi_0 = *_0 J(\dot\varphi_1+\dot\varphi_7+\dot\varphi_{27})=*_0\left(\frac{4}{3}\dot\varphi_1+\dot\varphi_7-\dot\varphi_{27}\right).
\end{align}

As will become clear later, it will be important for our method to consider solutions with fixed \emph{balanced class}
$$
[e^{-4\phi}\psi] = [\psi_0] \in H^4(M,\RR).
$$
For deformations within the balanced class $[\psi_0]$, we have that
$$
\dot \chi \in d \Omega^3.
$$
Key to our development is that, along such deformations, the linearization of the equation (see Lemma \ref{lem:Lich1G2})
\begin{gather}
\label{eq:LichGravitino7systembis}
\begin{split}
- \frac{7}{12} d\tau_0 \wedge  \varphi  & = \pi_7 dH
\end{split}
\end{gather}
is satisfied. Using this, we extend the three-term complex introduced in \cite{Clarke_Mario_Tipler_infintesimal_moduli_killing}, to a complex $(D^*)$, as follows:
\begin{align}\label{eq:Lcomplex}
(D^*) \qquad 0 \lra{} D^0 \lra{\mathbf{P}} D^1 \lra{\mathbf{D}} D^2 \lra{\mathbf{Q}} D^3 \lra{} 0,
\end{align}
where
\begin{align}\label{eq:Lcomplexspaces}
D^0 &= \Omega^0(TM) \oplus \Omega^0(\ad P), &  D^1 &= \Omega^0_0 \oplus d\Omega^3 \oplus \Omega^1(\ad P) \\
D^2 & = d\Omega^3 \oplus \Omega^6(\ad P), & D^3 &=  d\Omega^1 \oplus \Omega^7(\ad P),
\end{align}
for $\Omega_0^0$ is the space of smooth functions on $M$ with zero mean with respect to $\varphi_0$, and
\begin{equation}\label{eq:Dcomplexop}
\begin{split}
\mathbf{P}(\dot V, \dot \xi) & = (0,d(\dot V \lrcorner \psi_0), d_{\theta_0}\dot \xi + \dot V \lrcorner F_{\theta_0}),\\
\mathbf{D}(\dot \phi,\dot \chi,\dot a) & = (\mathbf{B}(\dot \phi,\dot \chi), d_{\theta_0}\dot{a}\wedge\psi_0 + F_{\theta_0}\wedge\dot{\chi}),\\
\mathbf{Q}(\rho,\beta) & = d*_0(\varphi_0 \wedge *_0\rho) \oplus d_{\theta_0}\beta.
\end{split}
\end{equation}
Here, $\mathbf{B}$ is the infinitesimal variation of the operator $dH_{\varphi,\phi}$ at $(\varphi_0,0)$, where
$$
H_{\varphi,\phi} := \frac{7}{6}\tau_0\varphi - 4d\phi \iprod\psi - *d \varphi.
$$
In the next result we study in depth the properties of the operator $\mathbf{B}$. For $V \in \Omega^0(TM)$, we introduce the operator
\begin{equation}\label{eq: P0operator}
\mathbf{P}_0(V) = d(V \lrcorner \psi_0) \in d \Omega^3.
\end{equation}

\begin{lemma}\label{lem:Bop}
Given $(\dot\phi,\dot\chi) \in \Omega^0_0 \oplus d\Omega^3$, one has
$$
\mathbf{B}(\dot\phi,\dot\chi)= \mathbf{B}_0(\dot\chi) - \mathbf{P}_0(\nabla \dot \phi).
$$
where $\mathbf{B}_0 \colon d\Omega^3 \to d\Omega^3$ is the differential operator defined by 
\begin{equation}\label{eq:B0operator}
\mathbf{B}_0(\dot\chi)= \frac{7}{6} d \dot\tau_0(\dot \chi) \wedge \varphi_0 -  d d^{*_0}\left(*_0 J^{-1}*_0\dot \chi \right),  \qquad  \dot \tau_0(\dot \chi) = \frac{1}{7} \langle d^{*_0} \dot \chi,\varphi_0\rangle.
\end{equation}
Furthermore, for any $\dot \chi_1,\dot \chi_2 \in d\Omega^3$, one has
\begin{equation}\label{eq:B0selfadjoint}
\langle\mathbf{B}_0(\dot\chi_1), \dot \chi_2 \rangle_{L^2} = - \langle *_0 J^{-1}*_0\dot \chi_1, \Delta \dot \chi_2 \rangle_{L^2} + \frac{49}{6} \langle \dot \tau_0(\dot \chi_1), \dot \tau_0(\dot \chi_2) \rangle_{L^2},
\end{equation}
for $\Delta = dd^{*_0} + d^{*_0}d$, and therefore $\mathbf{B}_0$ is self-adjoint.
\end{lemma}

\begin{proof}
A direct calculation shows that
\[
\mathbf{B}(\dot\phi,\dot\chi)= d \left(\frac{7}{6} \dot\tau_0\varphi_0 - *_0d \dot{\varphi} - 4\nabla \dot \phi \lrcorner \psi_0\right),
\]
where $\dot \tau_0 = \dot \tau_0(\dot \chi)$ is given by 
$$
7 \dot \tau_0 = *_0 \left(d(J^{-1}*_0 \dot \chi) \wedge \varphi_0\right) = *_0 \left(d(J^{-1}(*_0 \dot \chi)_7) \wedge \varphi_0\right) = *_0 \left(d(*_0 \dot \chi) \wedge \varphi_0\right) = \langle d^{*_0} \dot \chi,\varphi_0\rangle.
$$
Using that $\dot \varphi = J^{-1}*_0 (\dot \chi + 4\dot \phi \psi_0)$, one has
\begin{align*}
\mathbf{B}(\dot\phi,\dot\chi)
& = d \left(\frac{7}{6} \dot\tau_0\varphi_0 - *_0d( J^{-1}*_0\dot \chi) - 3 *_ 0(d \dot{\phi} \wedge \varphi_0) - 4\nabla \dot \phi \lrcorner \psi_0\right)\\
& = d \left(\frac{7}{6} \dot\tau_0\varphi_0 - *_0d( J^{-1}*_0\dot \chi) + 3 \nabla \dot{\phi} \lrcorner \psi_0 - 4\nabla \dot \phi \lrcorner \psi_0\right)\\
& = \frac{7}{6} d \dot\tau_0 \wedge \varphi_0 -  d d^{*_0}\left(*_0 J^{-1}*_0\dot \chi \right) - \mathbf{P}_0(\nabla \dot \phi).
\end{align*}
Finally, \eqref{eq:B0selfadjoint} follows from
\begin{align*}
\langle\mathbf{B}_0(\dot\chi_1), \dot \chi_2 \rangle_{L^2} & = - \langle *_0 J^{-1}*_0\dot \chi_1, dd^{*_0} \dot \chi_2 \rangle_{L^2} + \frac{7}{6} \langle \dot \tau_0(\dot \chi_1)\varphi_0, d^{*_0}\dot \chi_2 \rangle_{L^2}\\
& = - \langle *_0 J^{-1}*_0\dot \chi_1, \Delta \dot \chi_2 \rangle_{L^2} + \frac{7}{6} \langle \dot \tau_0(\dot \chi_1), \langle d^{*_0}\dot \chi_2,\varphi_0\rangle \rangle_{L^2}
\end{align*}
where we have used that $dd^{*_0} \dot \chi_2 = \Delta \dot \chi_2$, as $\dot \chi_2 \in d \Omega^3$. This implies that $\mathbf{B}_0$ is self-adjoint, since $\varphi_0$ is torsion-free, and hence $\Delta$ commutes with $*_0$ and $J^{-1}$.
\end{proof}

For later use, it is useful to calculate explicit formulas for formal adjoints of the operators $\mathbf{P}$ and $\mathbf{Q}$ above. In order to do this, in the sequel we fix a \emph{positive definite} metric $\langle , \rangle_0$ on $\mathfrak{k}$ invariant under the adjoint action of $K$ on $\mathfrak{k}$, and consider the $L^2$-pairings on the vector spaces $D^j$ induced by $\varphi_0$ and $\langle , \rangle_0$. We introduce the operator
\begin{equation}\label{eq:Q0operator}
\mathbf{Q}_0 \colon d \Omega^3 \to d \Omega^1 \colon \dot \chi \mapsto d*_0(\varphi_0 \wedge *_0\dot \chi).
\end{equation}
Note that $\mathbf{Q} = \mathbf{Q}_0 \oplus d_{\theta_0}$, in the definition of the complex \eqref{eq:Lcomplex} above.

\begin{lemma}\label{lem:Q0*op}
The following holds:
\begin{enumerate}
    \item for any choice of local orthonormal frame $e_j$ of $TM$, the $L^2$-adjoint of the operator $\mathbf{P}$ in \eqref{eq:Dcomplexop} is given by
$$
\mathbf{P}^*(f,\chi,a) = \left( g^{-1}\left(*_0((d^{*_0}\chi) \wedge \varphi_0) + \sum_j \langle F_{\theta_0}(\cdot,e_j),a(e_j)\rangle_0\right),d_{\theta_0}^{*_0}a\right).
$$

\item the $L^2$-adjoint of the operator $\mathbf{Q}$ in \eqref{eq:Dcomplexop} is given by
$$
\mathbf{Q}^*(\gamma,\xi) = (\mathbf{Q}^*_0\gamma,d_{\theta_0}^{*_0}\xi) 
$$
where \begin{equation}\label{eq:Q0*}
\mathbf{Q}^*_0\gamma = \Pi_{ex}(d^{*_0} \gamma \wedge  \varphi_0),
\end{equation}
for $\Pi_{ex} \colon \Omega^4 \to d\Omega^3$ the $L^2$-orthogonal projection with respect to $\varphi_0$. Furthermore, given $\alpha \in \Omega^1$ such that 
$$
\gamma = d \alpha, \qquad d^{*_0} \alpha = 0,
$$
one has
\begin{equation}\label{eq:Q0*gf}
\mathbf{Q}^*_0\gamma = dd^{*_0}(\alpha \wedge \varphi_0) = - d*_0d(\alpha^\sharp \lrcorner \psi_0).
\end{equation}
    
\end{enumerate}

\end{lemma}

\begin{proof}
The proof of (1), as well as \eqref{eq:Q0*}, follow from straightforward calculations, and are left to the reader. Given $\alpha \in \Omega^1$ as in the statement, using that $\varphi_0$ is torsion-free, one has
$$
\mathbf{Q}^*_0\gamma = \Pi_{ex}(d^{*_0} d\alpha \wedge  \varphi_0) = \Pi_{ex}((\Delta \alpha) \wedge \varphi_0) = \Pi_{ex}\Delta(\alpha \wedge \varphi_0) = dd^{*_0}(\alpha \wedge \varphi_0) = - d*_0d(\alpha^\sharp \lrcorner \psi_0).
$$
\end{proof}

\subsection{Ellipticity in subspaces}\label{sec:elliptic}

We note that the differential operators $\mathbf{P}$ and $\mathbf{Q}$, in the definition of the complex \eqref{eq:Lcomplex}, have degree one, but $\mathbf{D}$ has degree two. In this section we prove that the sequence \eqref{eq:Lcomplex} has analogous properties as an elliptic complex of multi-degree differential operators, in the sense of Douglis-Nirenberg \cite{Douglis1955InteriorEF}, applying the theory of \emph{elliptic operators in subspaces}, introduced by Savin-Sternin \cite{Savin1999}. For the general theory of linear multi-degree elliptic differential operators we refer to \cite{LM1,LM2}. Consider a sequence of linear multidegree differential operators on a compact manifold $M$
\begin{equation}\label{eq:abscomplex}
(E^*) \qquad \qquad  0 \lra{}  E^0 \lra{\mathbf{L}^0} E^1  \lra{\mathbf{L}^1} \ldots \lra{\mathbf{L}^{n-1}}  E^n \lra{} 0.
\end{equation}
At this point, we do not impose that $E^*$ is a complex. We assume that each $E^k$ has a direct sum decomposition
$$
E^k = \bigoplus_{j=1}^{m_k} E_j^k,
$$
and $\mathbf{L}^k \colon \Omega^0(E^k) \to \Omega^0(E^{k+1})$ is a linear
differential operator with corresponding decomposition $\mathbf{L}^k =
\oplus_{i,j}\mathbf{L}_{ij}^k$.

\begin{definition}\label{def:multidegree}
  We say that two tuples $\mathbf{t} = (\mathbf{t}^0,\ldots,\mathbf{t}^{n-1})$ and $\mathbf{s} = (\mathbf{s}^1,\ldots,\mathbf{s}^n)$ of tuples, $\mathbf{t}^k = (t_1^k, \ldots, t_{m_{k}}^k)$ and $\mathbf{s}^k =
  (s_1^k, \ldots, s_{m_{k}}^k)$ of non-negative integers, form a system of orders
  for $E^*$ if for each $1 \leq j \leq m_k$, $1 \leq i \leq m_{k+1}$ we
  have order $\mathbf{L}_{ij}^k \leq t_j^k - s_i^{k+1}$ (if $t_j^k - s_i^{k+1} < 0$ then $\mathbf{L}_{ij} = 0$). The $(\mathbf{t},\mathbf{s})$-principal part
  of $\mathbf{L}$ is obtained by replacing each $\mathbf{L}_{ij}^k$ by
  its terms which are exactly of order $t_j^k - s_i^{k+1}$, and the $(\mathbf{t},\mathbf{s})$-principal symbol $\sigma_{\mathbf{t},\mathbf{s}}(\mathbf{L}_{ij}^k)$ of $\mathbf{L}$ is
  obtained by replacing each $\mathbf{L}_{ij}^k$ with its $t_j^k - s_i^{k+1}$
  principal symbol.
\end{definition}

Assume now that there are degree zero pseudodifferential projections
$$
\Pi_{E^k} = \bigoplus_{j=1}^{m_k} \Pi_{E_j^k},
$$
with \emph{even symbol}, in the sense that, for all $x \in M$ and $0 \neq \nu \in T_x^*M$, we have
$$\
\sigma_0(\Pi_{E^k})_{(x,-\nu)} = \sigma_0(\Pi_{E^k})_{(x,\nu)}.
$$
Assume that the $\mathbf{L}^k$ act in the subspaces determined by the projections, that is,
\begin{align}\label{eq:compinsub}
\mathbf{L}^k (\operatorname{Im} \Pi_{E^{k}}) \subset \operatorname{Im} \Pi_{E^{k+1}}.
\end{align}
Then, the sequence $E^*$ in \eqref{eq:abscomplex} is called a \emph{complex in subspaces}, if the induced sequence
$$
(E^*_\Pi) \qquad \qquad 0 \lra{}  \operatorname{Im} \Pi_{E^{0}} \lra{\mathbf{L}^0} \operatorname{Im} \Pi_{E^{1}}  \lra{\mathbf{L}^1} \ldots \lra{\mathbf{L}^{n-1}}  \operatorname{Im} \Pi_{E^{n}} \lra{} 0.
$$
is a complex. There is a criterion for the Fredholm property of complexes of this form, which we recall next.

\begin{definition}\label{def:ellipticsub}
  We say that the sequence $E^*$ is \emph{elliptic in subspaces}, for a system of orders $(\mathbf{t},\mathbf{s})$ and degree zero pseudodifferential projections $ \Pi_{E^*}$, if the induced sequence $E^*_\Pi$ is a complex and the following sequence of $(\mathbf{t},\mathbf{s})$-principal symbols is exact
  $$
0 \lra{}  \operatorname{Im} \sigma_0(\Pi_{E^{0}}) \lra{\sigma_{\mathbf{t},\mathbf{s}}(\mathbf{L}^0)} \operatorname{Im}\sigma_0(\Pi_{E^{1}})  \lra{\sigma_{\mathbf{t},\mathbf{s}}(\mathbf{L}^1)} \ldots \lra{\sigma_{\mathbf{t},\mathbf{s}}(\mathbf{L}^{n-1})}  \operatorname{Im} \sigma_0(\Pi_{E^{n}}) \lra{} 0.
$$
\end{definition}

By standard arguments and the general theory for elliptic operators in subspaces in \cite{Savin1999}, a complex elliptic in subspaces satisfies the usual Fredholm properties of an elliptic complex, and therefore we have associated orthogonal decompositions of each subspace 
$$
\operatorname{Im} \Pi_{E^{k}} = \mathbf{L}^{k-1} (\operatorname{Im} \Pi_{E^{k-1}}) \oplus (\mathbf{L}^{k})^* (\operatorname{Im} \Pi_{E^{k+1}}) \oplus H^{k}(E^*_\Pi)
$$ 
and finite dimensional cohomologies 
$$
H^k(E^*_\Pi) \cong \ker \mathbf{L}^{k} \cap \ker (\mathbf{L}^{k-1})^* \cap \operatorname{Im} \Pi_{E_k}
$$
We apply next this general theory to the situation of our interest:

\begin{lemma}\label{lem:elliptic}
The sequence \eqref{eq:Lcomplex} is a complex of multi-degree differential operators elliptic in subspaces.
\end{lemma}

\begin{proof}

Following the notation in \eqref{eq:abscomplex}, we consider the sequence of differential operators
\begin{align*}
(E^*) \qquad 0 \lra{} \Omega^0(TM) \oplus \Omega^0(\ad P) \lra{\mathbf{P}} \Omega^0 \oplus \Omega^4 \oplus \Omega^1(\ad P) \lra{\mathbf{D}} & \\ \qquad \qquad \lra{} \Omega^4 \oplus \Omega^6(\ad P) \lra{\mathbf{Q}}  & \Omega^2 \oplus \Omega^7(\ad P) \lra{} 0,
\end{align*}
where $\mathbf{P}$, $\mathbf{Q}$ and $\mathbf{D}$ are as in \eqref{eq:Dcomplexop}.  Consider the degree zero pseudodifferential projections
$$
\Pi_{E_0} = \Id, \qquad \Pi_{E_1} = \Pi_0 \oplus \Pi_{ex} \oplus \Id, \qquad \Pi_{E_2} = \Pi_{ex} \oplus \Id, \qquad \Pi_{E_3} = \Pi_{ex} \oplus \Id
$$
where $\Pi_{ex}:\Omega^k\to d\Omega^{k-1}$ and $\Pi_0\:\Omega^0\to\Omega^0_0$ are given by
\begin{align*}
    \Pi_{ex}(\beta)=dd^{*_0}G_{\varphi_0}\beta, \qquad \Pi_0(f)=f-\frac{1}{\Vol(M)}\int_M f\vol,
\end{align*}
and $G_{\varphi_0}$ denotes the Green operator defined by $\varphi_0$. The principal symbols
\begin{align*}
\sigma_0(\Pi_{ex})_{(x,\nu)}(\beta)=\frac{1}{|\nu|^2}\nu\wedge\left(\nu^\sharp\lrcorner\beta\right) \qquad  \sigma_0(\Pi_{0})_{(x,\nu)}(f_0)=f_0,
\end{align*}
are even, and hence so are the simbols of $\Pi_{E_j}$, for $j= 0, 1, 2, 3$. The compatibility condition \eqref{eq:compinsub} is trivially satisfied, and the corresponding complex in subspaces $E^*_\Pi$ coincides with the complex $D^*$ in \eqref{eq:Lcomplex}. Consider the tuples $\mathbf{t} = (\mathbf{t}^0,\mathbf{t}^1,\mathbf{t}^{2})$ and $\mathbf{s} = (\mathbf{s}^1,\mathbf{s}^2,\mathbf{s}^3)$, where
\begin{align*}
\mathbf{t}^0 = (2,2), \qquad \mathbf{t}^1 = (2,2,2), \qquad \mathbf{t}^2 = (2,2), \\
\mathbf{s}^1 = (1,1,1), \qquad \mathbf{s}^2 = (0,1), \qquad \mathbf{s}^3 = (1,1).
\end{align*}
Then, it is not difficult to see that $(\mathbf{t},\mathbf{s})$ is a system of orders for $E^*$, and the corresponding principal parts define a complex in subspaces given by a direct sum, similarly as in \cite[(3.12) \& (3.13)]{Clarke_Mario_Tipler_infintesimal_moduli_killing}. The two factors are given by
\begin{align}\label{eq: complex_on_M}
0 \lra{}    &\Omega^0(TM)  \lra{\mathbf{P}_0} \Omega^0_0 \oplus d\Omega^3  \lra{\mathbf{D}_0} d\Omega^3  \lra{\mathbf{Q}_0} d\Omega^1 \lra{}  0\\  \label{eq:complex_on_P}
  0 \lra{}  \Omega^0(\ad &P) \lra{\mathbf{P}_1}  \Omega^1(\ad P) \lra{\mathbf{D}_1} \Omega^6(\ad P) \lra{\mathbf{Q}_1}  \Omega^7(\ad P) \lra{} 0,
\end{align}
where 
\begin{align*}
\mathbf{P}_0(\dot V) & = (0,d(\dot V \lrcorner \psi_0)),  & \bfP_1(\dot \xi)&=d_{\theta_0}\dot \xi,\\
\mathbf{D}_0(\dot \phi,\dot \chi)&= d\left(\frac{1}{6}\langle d^{*_0}\dot{\chi},\varphi_0\rangle\varphi_0-d^{*_0}\left(J^{-1}\dot{\chi}-\dot{\phi}\psi_0\right)\right) , & \bfB_1(\dot a)&= d_{\theta_0}\dot{a}\wedge\psi_0, \\
\mathbf{Q}_0(\rho) & = d*_0(\varphi_0 \wedge *_0\rho), & \bfQ_1(\beta)&=d_{\theta_0}\beta.
\end{align*}
Notice that \eqref{eq:complex_on_P} is the deformation complex of $\rG_2$-instantons \eqref{eq:Icomplex}, so we just need to prove that \eqref{eq: complex_on_M} is elliptic in subspaces (cf. Definition \ref{def:ellipticsub}). For simplicity in the notation, in the sequel we omit the subscript $(\mathbf{t},\mathbf{s})$ and $0$ in the symbol maps. Let $x\in M$ and $0\neq\nu\in (T_xM)^*$, the principal symbol of the operators $\bfP_0$, $\bfB_0$ and $\bfQ_0$ given by \eqref{eq: P0operator}, \eqref{eq:B0operator} and \eqref{eq:Q0operator}, respectively, are
\begin{align*}
    \sigma(\bfP_0)_{(x,\nu)}(V)=&(0,\nu\wedge(V\lrcorner \psi_0))\\
    \sigma(\bfB_0)_{(x,\nu)}(f,\beta)=&\nu\wedge\left[\frac16\langle\nu^\sharp\lrcorner\beta,\varphi_0\rangle\varphi_0-\nu^\sharp\lrcorner\left(J^{-1}\beta-f\psi_0\right)\right]\\
    \sigma(\bfQ_0)_{(x,\nu)}(\beta)=&\nu\wedge *_0(\varphi_0\wedge*_0\beta).
\end{align*}
Let $V\in \ker\left(\sigma(\bfP_0)_{(x,\nu)}\right)$, then we have
$$
\langle V,\nu^\sharp\rangle=0 \qandq \nu^\sharp\times V=0.
$$
Thus, $0=\nu^\sharp\times\left(\nu^\sharp\times V\right)=\langle\nu^\sharp, V\rangle \nu^\sharp-|\nu|^2V$ (see \cite[(2.10)]{salamon2017notes}) and hence $V=0$. 

Now, let $(f,\beta)\in \Im(\sigma(\Pi_{0}\oplus\Pi_{ex})_{(x,\nu)})$, such that $\sigma(\bfB_0)_{(x,\nu)}(f,\beta)=0$ then
$$
\frac16\langle\nu^\sharp\lrcorner\beta,\varphi_0\rangle\varphi_0-\nu^\sharp\lrcorner(J^{-1}\beta)+f(\nu^\sharp\lrcorner\psi_0)=\frac{1}{6|\nu|^2}\langle\nu^\sharp\lrcorner\beta,\varphi_0\rangle \nu\wedge(\nu^\sharp\lrcorner\varphi_0)
$$
and taking its inner product with $\varphi_0$, we get $\langle\nu^\sharp\lrcorner\beta,\varphi_0\rangle=0$.  Thus, we obtain 
 $$
0=\nu^\sharp\lrcorner\left(J^{-1}\beta-f\psi_0\right)=-*_0\left(\nu\wedge\left(*_0J^{-1}\beta-f\varphi_0\right)\right)
 $$
 then $*_0J^{-1}\beta-f\varphi_0=\nu\wedge\gamma$ for some $\gamma\in\Lambda^2$. Writing $\gamma=\gamma_7+\gamma_{14}$, we get
$$
\beta-\frac43 f\psi_0=*_0J(\nu\wedge\gamma_7)+*_0J(\nu\wedge\gamma_{14}),
$$
Similar to the proof of \cite[Proposition 3.4]{Clarke_Mario_Tipler_infintesimal_moduli_killing}, since $\nu\wedge\beta=\nu\wedge(*_0J(\nu\wedge\gamma_7))=\left(\nu\wedge(*_0J(\nu\wedge\gamma_{14}))\right)_7=0$ we have
$$
-\frac43 f\nu\wedge\psi_0=\left(\nu\wedge(*_0J(\nu\wedge\gamma_{14}))\right)_{14}
$$
then $f=0$ and $\nu\wedge(*_0J(\nu\wedge\gamma_{14}))=0$. Using \cite[Lemma 3.2 - (3)]{Clarke_Mario_Tipler_infintesimal_moduli_killing} we obtain
$$
  0=\nu^\sharp\lrcorner\left(\nu\wedge\gamma_{ 14} +\frac13*_0((\nu^\sharp\lrcorner\gamma_{ 14})\wedge\varphi_0)\right)+\frac13\nu\wedge(\nu^\sharp\lrcorner\gamma_{ 14}).
$$
Hence $\nu^\sharp\lrcorner\gamma_{ 14}=0$ and then $\nu^\sharp\lrcorner\left(\nu\wedge\gamma_{ 14}\right)=0$, so 
$$
\beta=*_0J(\nu\wedge\gamma_7)=*_0J(\nu\wedge(X\lrcorner\varphi_0)).
$$
We claim that $*_0J(\nu\wedge(X\lrcorner\varphi_0))=\nu\wedge(X\lrcorner \psi_0)$. Indeed, denote 
\begin{align*}
*_0J(\nu\wedge(X\lrcorner\varphi_0))=&a_1\psi_0+\alpha_1\wedge\varphi_0+*_0(S_1\diamond\varphi_0), \\\ \nu\wedge(X\lrcorner \psi_0)=&a_2\psi_0+\alpha_2\wedge\varphi_0+*_0(S_2\diamond\varphi_0)
\end{align*}
For the first component, we have
\begin{align*}
    a_1=&\frac{1}{7}\langle *_0J(\nu\wedge(X\lrcorner\varphi_0)),\psi_0\rangle\\
    =&\frac{4}{21}\langle \nu\wedge(X\lrcorner\varphi_0)),\varphi_0\rangle=\frac{4}{7}\langle X,\nu^\sharp\rangle\\
    =&\frac{1}{7}\langle X\lrcorner\psi_0,\nu^\sharp\lrcorner\psi_0\rangle=a_2.
\end{align*}
For the second component, using the contraction identity $\varphi_{aij}\psi_{bcij}=4\varphi_{abc}$ \cite[Lemma A.9]{Karigiannis2008_flowsI}, we get
\begin{align*}
    \alpha_1^i=&\frac14\langle \nu\wedge(X\lrcorner\varphi_0),*_0(e^i\wedge\varphi_0)\rangle=-\frac{1}{4!}\left(\nu\wedge(X\lrcorner\varphi_0)\right)_{abc}(\psi_0)_{iabc}\\
    =&-\frac{1}{8}\nu_aX_m(\varphi_0)_{mbc}(\psi_0)_{iabc}=-\frac{1}{2}\nu_aX_m(\varphi_0)_{mia}
\end{align*}
and similarly,
\begin{align*}
    \alpha_2^i=&\frac14\langle \nu\wedge(X\lrcorner\psi_0),e^i\wedge\varphi_0\rangle=\frac{1}{4!}\left(\nu\wedge(X\lrcorner\psi_0)\right)_{iabc}(\varphi_0)_{abc}\\
    =&\frac{1}{4!}\left(\nu_iX_m(\psi_0)_{mabc}-3\nu_aX_m(\psi_0)_{mibc}\right)(\varphi_0)_{abc}=-\frac{1}{2}\nu_aX_m(\varphi_0)_{ami}.
\end{align*}
Finally, for the third term, using \cite[Lemma A.8 and A.10]{Karigiannis2008_flowsI}, we obtain\begin{align*}
    (S_2)_{ij}=&2a_2g_{ij}-\frac{1}{24}\left(\left(\nu\wedge(X\lrcorner\psi_0)\right)_{iabc}(\psi_0)_{jabc}+\left(\nu\wedge(X\lrcorner\psi_0)\right)_{jabc}(\psi_0)_{iabc}\right)\\
    =&\frac{8}{7}\langle X,\nu^\sharp\rangle g_{ij}-\frac{1}{2}\left(X_i\nu_j+X_j\nu_i+2\langle X,\nu^\sharp\rangle g_{ij}\right)\\
   =& \frac{1}{7}\langle X,\nu^\sharp\rangle g_{ij}-\frac{1}{2}\left(X_i\nu_j+X_j\nu_i\right)
\end{align*}
and
\begin{align*}
    (S_1)_{ij}=&\frac{9}{8}a_1g_{ij}-\frac{1}{8}\left(\left(\nu\wedge(X\lrcorner\varphi_0)\right)_{iab}(\varphi_0)_{jab}+\left(\nu\wedge(X\lrcorner\varphi_0)\right)_{jab}(\varphi_0)_{iab}\right)\\
     =&\frac{9}{14}\langle X,\nu^\sharp\rangle g_{ij}-\frac{1}{2}\left(X_i\nu_j+X_j\nu_i+\langle X,\nu^\sharp\rangle g_{ij}\right)\\
     =& \frac{1}{7}\langle X,\nu^\sharp\rangle g_{ij}-\frac{1}{2}\left(X_i\nu_j+X_j\nu_i\right).
\end{align*}
Therefore $\beta=\nu\wedge(X\lrcorner\psi_0)\in \Im\left(\sigma(\bfP_0)_{(x,\nu)}\right)$.

On the other hand, for $\nu\wedge\alpha\in \sigma(\Pi_{ex})_{(x,\nu)}:=\nu\wedge\Lambda^1$, we easily verify that $$
\nu\wedge\alpha=\sigma(\bfQ_0)_{(x,\nu)}(\nu\wedge\beta) \quad \textrm{ for } \qquad \beta=\frac{1}{2|\nu|^2}(\nu\times\alpha)^\sharp\lrcorner\psi_0.
$$ 
Thus, we have that the induced complex \eqref{eq: complex_on_M} of principal symbols is exact on 
$$
T_xM, \quad \Im(\sigma(\Pi_{0}\oplus\Pi_{ex})_{(x,\nu)})=\R\oplus \nu\wedge\Lambda^3 \qandq \sigma(\Pi_{ex})_{(x,\nu)}=\nu\wedge\Lambda^1.
$$
It remains to prove that it is exact on $\nu\wedge\Lambda^3$. We already have 
$$
\Im(\sigma\left(\bfB_0\right)_{(x,\nu)})\subseteq\ker\left(\sigma(\bfQ_0)_{(x,\nu)}\right).
$$
So, using the rank-nullity theorem, we have
\begin{align*}
\dim(\ker\left(\sigma(\bfQ_0)_{(x,\nu)}\right))=&\dim (\nu\wedge\Lambda^3)-\dim(\Im(\sigma\left(\bfQ_0\right)_{(x,\nu)})=35-6=29,\\
\dim(\Im\left(\sigma(\bfB_0)_{(x,\nu)}\right))=&\dim (\R\oplus \nu\wedge\Lambda^3)-\dim(\ker(\sigma\left(\bfB_0\right)_{(x,\nu)})=36-7=29,
\end{align*}
since $\dim(\ker(\sigma\left(\bfB_0\right)_{(x,\nu)})=\dim(\Im(\sigma\left(\bfP_0\right)_{(x,\nu)})$, and the proof follows. 
\end{proof}

\subsection{Comparison with the $\rG_2$-instanton complex}\label{sec:complexcomparison}

Our next goal is to establish a comparison between the deformation complex \eqref{eq:Lcomplex} and the $\rG_2$-instanton deformation complex for $\theta_0$ with respect to the torsion-free $\rG_2$-structure $\varphi_0$. Consider the complex \eqref{eq:Icomplex} with $\theta = \theta_0$ and $\tilde \psi = \psi_0$ and the morphism of complexes 
$$
j^* \colon (I^*) \to (D^*),
$$
explicitly defined by
\begin{equation*}
\xymatrix{
\Omega^0(TM) \oplus \Omega^0(\ad P) \ar[r]^{\mathbf{P}} &  \Omega^0_0 \oplus d\Omega^3 \oplus \Omega^1(\ad P) \ar[r]^{\mathbf{D}} &  d\Omega^3 \oplus \Omega^6(\ad P) \ar[r]^{\mathbf{Q}}  & d\Omega^1 \oplus \Omega^7(\ad P)\\
\Omega^0(\ad P) \ar[r]^{d_{\theta_0}} \ar[u]_ {0 \oplus \Id} & \Omega^1(\ad P) \ar[r]^{\psi_0 \wedge d_{\theta_0}} \ar[u]_ {0 \oplus 0 \oplus \Id} & \Omega^6(\ad P) \ar[r]^{d_{\theta_0}} \ar[u]_ {0 \oplus \Id} &  \Omega^7(\ad P) \ar[u]_ {0 \oplus \Id}.
	}
\end{equation*}

\begin{lemma}\label{lem:quasiiso}
Assume that $b_1(M) = 0$. Then, $j^*$ is a quasi-isomorphism, that is, for any $k=0, 1, 2, 3$, the map $j^k \colon I^k \to D^k$ induces an isomorphism in cohomology
$$
j_k \colon \cH^k_{\theta_0} \cong H^k(D^*).
$$
\end{lemma}

\begin{proof}
Assume that $ \mathbf{P}(\dot V,\dot \xi) = 0$. Then, $d(\dot V \lrcorner \psi_0) = 0$ and therefore $\dot V$ is a Killing vector field. Since $\varphi_0$ is Ricci flat, by the B\"ochner identity $\dot V$ is parallel, and its dual a harmonic one-form, which vanishes by the assumption $b_1(M) = 0$. Consequently, $d_{\theta_0} \dot \xi = 0$ and the map $j_0 \dot \xi = (0,\dot \xi)$ induces an isomorphism $\cH^0_{\theta_0}  \cong H^0(D^*)$.

Assume now that $\mathbf{D}(\dot \phi, \dot \chi,\dot a) = 0$. Taking variations in \eqref{eq:LichGravitino7systembis} along $\dot \chi = d\beta$, we obtain
$$
- \frac{7}{12} d \dot{\tau}_0 \wedge  \varphi _0 = \pi_7 \mathbf{B}(\dot \phi, \dot \chi) = 0,
$$
and therefore $\dot{\tau}_0$ is constant. Using now
$$
7 \dot{\tau}_0\int_M \Vol_{0} = \int_M d\dot \varphi \wedge \varphi_0 = \int_M d(\dot \varphi \wedge \varphi_0) = 0
$$ 
it follows that $\dot{\tau}_0 = 0$, and therefore \cite[Proposition 3.3]{Clarke_Mario_Tipler_infintesimal_moduli_killing} applies. Using this, $\mathbf{B}(\dot \phi,\dot \chi) = 0$ implies that $\dot \phi$ is constant, and therefore it must vanish since $\dot \phi \in \Omega_0^0$. Furthermore, $d \dot \varphi = 0$ and there exists a harmonic three-form $h$ on $(M,\varphi_0)$ such that
$$
\dot \varphi = h + d(\dot V \lrcorner \varphi_0)
$$
for some vector field $\dot V$ on $M$. By assumption, $\dot \chi = d\beta$ and hence
$$
d\beta = *_0Jh + *_0 J d(\dot V \lrcorner \varphi_0) = *_0Jh +  d(\dot V \lrcorner \psi_0),
$$
where the last equality follows by diffeomorphism invariance of $*_\varphi \varphi = \psi$, which gives
$$
*_0J L_{\dot V}\varphi_0 = L_{\dot V}\psi_0.
$$
Since $*_0Jh$ is harmonic, it follows that $h = 0$ and 
$$
\dot \chi = d(\dot V \lrcorner \psi_0).
$$
Finally, by the Bianchi identity and the instanton condition for $\theta_0$, $\mathbf{D}(\dot \phi,\dot \chi,\dot a) = 0$ implies 
$$
0 = d_{\theta_0}\dot{a}\wedge\psi_0 +  F_{\theta_0}\wedge\dot{\chi} = d_{\theta_0}\dot{a}\wedge\psi_0 - d_{\theta_0}((\dot V \lrcorner F_{\theta_0}) \wedge \psi_0) = d_{\theta_0}( \dot a  - \dot V \lrcorner F_{\theta_0}) \wedge \psi_0.
$$
From the previous discussion, the map 
$$
t_1 \colon H^1(D^*) \to \cH^1_{\theta_0} \colon [(\dot \phi,\dot \chi, \dot a)] \mapsto [\dot a  - \dot V \lrcorner F_{\theta_0}]
$$
is well-defined and furthermore $t_1 \circ j_1 = j_1 \circ t_1 = \Id$, where we identify 
$$
\cH^1_{\theta_0} \cong \frac{\{ \dot a \in \Omega^1(\ad P): \quad d_{\theta_0} \dot a\wedge \psi_0 = 0\}}{d_{\theta_0}\Omega^0(\ad P)}.
$$
To prove that $j_2 \colon \cH^2_{\theta_0} \to H^2(D^*)$ is an isomorphism, we will use the positive definite metric $\langle , \rangle_0$ on $\mathfrak{k}$. Then, by ellipticity of the complex $I^*$ in \eqref{eq:Icomplex}, one has
$$
\cH^2_{\theta_0} \cong \{\tilde \beta \in \Omega^6(\ad P): \quad (\psi_0 \wedge d_{\theta_0})^*\tilde \beta = 0 \qandq d_{\theta_0} \tilde \beta =0\},
$$
where $(\psi_0 \wedge d_{\theta_0}))^* \colon \Omega^6(\ad P) \to \Omega^1(\ad P)$ is the formal adjoint of $\dot a \mapsto \psi_0 \wedge d_{\theta_0} \dot a$ with respect to the induced $L^2$ pairings. Using this, the map $j_2$ is given explicitly by
$$
j_2(\beta) = [(0,\beta)] \in H^2(D^*).
$$
Assume that $j_2(\beta)  = 0$, that is, there exists $(\dot \phi, \dot \chi, \dot a) \in D^1$ such that
$$
\mathbf{B}(\dot \phi,\dot \chi) = 0, \qquad \beta = d_{\theta_0} \dot a \wedge \psi_0 + F_{\theta_0} \wedge \dot \chi. 
$$
Arguing as for the case of $j_1$, it follows that $\dot \phi = 0$ and $\dot \chi = d(\dot V \lrcorner \psi_0)$ and hence
$$
\beta = d_{\theta_0}(\dot a - \dot V \lrcorner F_{\theta_0}) \wedge \psi_0.
$$
By assumption, $(\psi_0 \wedge d_{\theta_0})^*\beta = 0$, and therefore $\beta = 0$. This proves that $j_2$ is injective. To prove that $j_2$ is an isomorphism, using Lemma \ref{lem:elliptic}, we can identify
$$
H^2(D^*) \cong \{(\rho,\beta) \in D^2: \quad \mathbf{Q}(\rho,\beta) = 0 \qandq \mathbf{D}^*(\rho,\beta)= 0\},
$$
where $\mathbf{D}^* \colon D^2 \to D^1$ is the formal adjoint of $\mathbf{D}$ with respect to the induced $L^2$ pairings. Let $(\rho,\beta)  \in H^2(D^*)$, with the previous identification. Then, for any $(\dot \phi, \dot \chi, \dot a) \in D^1$, one has
\begin{equation}\label{eq:ortho}
\begin{split}
0 & = \langle \mathbf{D}(\dot \phi, \dot \chi, \dot a),(\rho,\beta) \rangle_{L^2} \\
& = \langle \mathbf{B}_0(\dot \chi),\rho \rangle_{L^2} - \langle \mathbf{P}_0(\nabla \dot \phi),\rho \rangle_{L^2} + \langle d_{\theta_0}\dot{a}\wedge\psi_0 + F_{\theta_0}\wedge\dot{\chi},\beta \rangle_{L^2}.
\end{split}
\end{equation}
In particular, this implies that $\beta \in (\operatorname{Im} (\dot a \mapsto \psi_0 \wedge d_{\theta_0} \dot a))^\perp$ and hence the map
$$
t_2 \colon H^2(D^*) \to \cH^2_{\theta_0} \colon (\rho, \beta) \mapsto \beta
$$
is well-defined. It suffices to prove that $t_2$ is injective. Assume that $\beta = 0$. Then, since $\rho \in (\operatorname{Im} \mathbf{B}_0)^\perp$ and $\mathbf{B}_0$ is self-adjoint on $d \Omega^3$ by Lemma \ref{lem:Bop}, it follows that $\mathbf{B}_0(\rho) = 0$. Arguing as for the case of $j_1$, it follows that $\rho = \mathbf{P}_0(V) = d(V \lrcorner \psi_0)$ for some $V \in \Omega^0(TM)$. Using now \cite[Proposition 2.3]{Grigorian2013}, we have 
$$
\pi_7 d(V \lrcorner \psi_0) = - \frac{1}{2} \curl V \wedge \varphi_0,
$$ 
and consequently 
$$
0 = \mathbf{Q}_0(\rho) = \mathbf{Q}_0\mathbf{P}_0(V) = - 2 d \operatorname{curl} V.
$$
Since $b_1(M)= 0$, $\operatorname{curl} V = dh$ and, using that $d\psi_0 = 0$
$$
0 = \operatorname{div} \operatorname{curl} V = - \Delta h,
$$
and therefore $\operatorname{curl} V = 0$, that is, $\pi_7dV^\flat = 0$. Using now that $\varphi_0$ is closed, it follows that
$$
|dV^\flat|^2_{L^2} = - \int_M dV^\flat \wedge  dV^\flat \wedge \varphi_0 = \int_M d\left(V^\flat \wedge  dV^\flat \wedge \varphi_0\right) = 0,
$$
and hence $dV^\flat = 0$. Consequently, $V = \nabla f$ for a smooth function $f$, given that $b_1(M)= 0$. Finally, taking $\dot \phi = f$ and $\dot \chi = 0$ in \eqref{eq:ortho}, we have
$$
0 = \langle \mathbf{P}_0(\nabla f),\rho \rangle_{L^2} = |\rho|_{L^2}^2,
$$
and hence $\rho = 0$, as claimed.

To finish, let $(\gamma,\xi) \in D^3$ such that 
$$
\mathbf{Q}^*(\gamma,\xi) = (\mathbf{Q}^*_0\gamma,d_{\theta_0}^{*_0}\xi) = 0,
$$
where $\mathbf{Q}^*_0 \colon d \Omega^1 \to d \Omega^3$ is the formal adjoint of $\mathbf{Q}_0$, given explicitly by \eqref{eq:Q0*}. Since $b_1(M) =0$, there exists a unique $\alpha \in \Omega^1$ such that 
$$
\gamma = d \alpha, \qquad d^{*_0} \alpha = 0,
$$
which gives (see \eqref{eq:Q0*gf})
$$
\mathbf{Q}^*_0\gamma = - d*_0d(\alpha^\sharp \lrcorner \psi_0).
$$
From this, it follows that
$$
0 = \langle \alpha^\sharp \lrcorner \psi_0, *_0\mathbf{Q}^*_0\gamma \rangle_{L^2} = - |d(\alpha^\sharp \lrcorner \psi_0)|^2_{L^2},
$$
and hence $\alpha$ is harmonic (see the case of $j_0$ above), and must vanish since $b_1(M) = 0$. Combined with Lemma \ref{lem:elliptic}, we conclude that $j^3$ induces isomorphisms
$$
H^3(D^*) \cong \ker  \mathbf{Q}^*  \cong \{*_0\xi \in \Omega^6(\ad P) \; | \; d_{\theta_0}^{*_0}\xi = 0\} \cong \cH^3_{\theta_0}.
$$
\end{proof}

In order to obtain an operator with control on the coKernel, we follow the strategy in Section \ref{sec:defmonopole} and \emph{fold} the complex \eqref{eq:Lcomplex}, using the positive definite metric $\langle , \rangle_0$ on $\mathfrak{k}$. Consider the differential operator
\begin{equation}\label{eq:Lcomplexfold}
D^3 \oplus D^1  \lra{\mathbf{L}} D^0 \oplus D^2,
\end{equation}
defined by
\begin{equation}\label{eq:Loperator}
\mathbf{L}=\left(\begin{array}{cc}
0 & \mathbf{P}^*\\
\mathbf{Q}^* &  \mathbf{D} 
\end{array}\right).
\end{equation}
where $\mathbf{P}^*$ and $\mathbf{Q}^*$ denote the adjoints with respect to the natural $L^2$-pairings induced by $\varphi_0$ and $\langle , \rangle_0$ (see Lemma \ref{lem:Q0*op}).

\begin{proposition}\label{prop:L}
Assume that $b_1(M) = 0$. Then
$$
\ker \mathbf{L} \cong  \cH^3_{\theta_0} \oplus \cH^1_{\theta_0}, \qquad \operatorname{coker} \mathbf{L} \cong  \cH^0_{\theta_0} \oplus \cH^2_{\theta_0}.
$$
Consequently, if $\theta_0$ is acyclic then $\mathbf{L}$ is an isomorphism.
\end{proposition}

\begin{proof}
Assume that $\mathbf{L}(x,y) = 0$, for $(x,y) \in D^3 \oplus D^1$. Then,
$$
\mathbf{Q}^* x + \mathbf{D}y = 0, \qquad \mathbf{P}^*y = 0.
$$
Using $\mathbf{Q} \circ \mathbf{D} = 0$ we obtain $\mathbf{Q}\mathbf{Q}^* x = 0$ and hence $\mathbf{Q}^* x = 0$ and $\mathbf{D}y  = 0$. Applying Lemma \ref{lem:elliptic}, we obtain
$$
x \in \operatorname{coker} \mathbf{Q} \cong H^3(D^*), \qquad y \in H^1(D^*),
$$
while the other inclusion is obvious. Similarly, $(w,z) \in \operatorname{coker} \mathbf{L}$ if and only if $\mathbf{L}^*(w,z)= 0$, that is,
$$
\mathbf{Q} z = 0, \qquad  \mathbf{D}^*z + \mathbf{P} w = 0.
$$
Using $\mathbf{P}^* \circ \mathbf{D}^* = 0$ we obtain $\mathbf{P}^*\mathbf{P} w = 0$ and hence $\mathbf{P} w = 0$ and $\mathbf{D}^*z = 0$. Applying Lemma \ref{lem:elliptic}, we obtain
$$
w \in \operatorname{ker} \mathbf{P} \cong H^0(D^*), \qquad z \in H^2(D^*),
$$
while the other inclusion is obvious. The proof follows from Lemma \ref{lem:quasiiso}.
\end{proof}

\section{Large volume solutions}\label{sec:largevolume7d}

\subsection{Main results}\label{sec:largevolume7dmain}

In this section we explain our method to construct compact \emph{large volume solutions} of the heterotic $\rG_2$ system \eqref{eq:heteroticG2}, and prove our main existence result. Following Section \ref{sec:heteroticG2def}, we fix a symmetric bilinear form $\langle , \rangle$ on $\mathfrak{k}$ invariant under the adjoint action of $K$ on $\mathfrak{k}$. Let $P$ be a principal $K$-bundle over $M$ with vanishing first Pontryagin class. Our method is by perturbation from a \emph{large volume solution}, in the limit where, formally, the pairing $\langle , \rangle$ degenerates to $0$.  We first note that the heterotic $\rG_2$ system \eqref{eq:heteroticG2} is invariant under rescaling of the $\rG_2$ three-form $\varphi$, except for the Bianchi identity. More precisely, given a positive constant $r > 0$, the pair $(r^3\varphi,\theta)$ satisfies the system \eqref{eq:heteroticG2} with $\tau_1 = d\phi$ if and only if $(\varphi,\theta,\phi)$ is a solution of 
\begin{equation}
\label{eq:heteroticG2epsilon}
\begin{split}
    F_\theta \wedge \psi
    & = 0,\\
    d (e^{-4\phi}\psi) & = 0,\\
    dH_\varphi - \varepsilon\langle F_\theta \wedge F_\theta \rangle
    & = 0,
\end{split}
\end{equation}
for $\varepsilon = 1/r^2$, that will be called in the following the \emph{$\varepsilon$-system}. Therefore, any solution of the $\varepsilon$-system with $\varepsilon > 0$ is related to the original heterotic $\rG_2$ system \eqref{eq:heteroticG2} after rescaling. In the limit $r \to +\infty$, solutions of the $\varepsilon$-system with $\tau_0 = 0$ are given, precisely, by a $\rG_2$-instanton bundle over a (torsion-free) $\rG_2$-holonomy manifold \cite[Proposition 3.1]{Clarke_Mario_Tipler_infintesimal_moduli_killing} (torsion solutions with $\tau_0 \neq 0$ can be found e.g. in \cite{fino2023twisted}). The next step is then to perturb a given solution with $\varepsilon=0$ to a solution with small $0 < \varepsilon \ll 1$, i.e.,
with large $r \gg 0$. As we will see, it will be important for our method to consider solutions with fixed \emph{balanced class}
$$
[e^{-4\phi}\psi] \in H^4(M,\RR).
$$
Moreover, in order for \eqref{eq:heteroticG2epsilon} to have a solution, the topological obstruction
\begin{equation}\label{eq:Anomallycohom}
p_1(P) = 0 \in H^4(M,\mathbb{R}),
\end{equation}
must be satisfied. This provides our starting point.

In order to have an invertible linearization of the equations, we consider instead the heterotic $\rG_2$-monopole $\varepsilon$-system (cf. \eqref{eq:heteroticG2monopole})
\begin{equation}
\label{eq:heteroticG2epsilonmonopole}
\begin{split}
    F_\theta \wedge \psi + * d_\theta \xi
    & = 0,\\
    d (e^{-4\phi}\psi) & = 0,\\
    dH_\varphi - \varepsilon\langle F_\theta \wedge F_\theta \rangle + dd^*(\alpha \wedge \varphi)
    & = 0,
\end{split}
\end{equation}
Since $M$ is assumed to be compact, a solution of this system is will be a solution of the heterotic $\rG_2$ system \eqref{eq:heteroticG2} with 
$$
\lambda = \frac{7}{12}\tau_0, \qquad
\tau_1 = d\phi,
$$
provided that we control the kernel of the operator $\mathbb{T}_\varphi$ in Proposition \ref{prop:monopolerigidityPCY}.

Suppose that $M$ is a $\rG_2$-manifold endowed with torsion-free $\rG_2$-structure $\varphi_0$. Let $\theta_0$ be a $\rG_2$-instanton on a principal $K$-bundle $P\rightarrow (M,\varphi_0)$ with vanishing first Pontryagin class, that is, satisfying \eqref{eq:Anomallycohom}. Consider the vector spaces 
\begin{align*}
Z & = d^{*_0}\Omega^2 \oplus \Omega^7(\ad P) \oplus  \Omega^0_0 \oplus d^{*_0} \Omega^4 \oplus \Omega^1(\ad P) \\
W & =  \Omega^0(TM) \oplus \Omega^0(\ad P)  \oplus d\Omega^3 \oplus \Omega^6(\ad P).
\end{align*}
We fix a \emph{positive definite} metric $\langle , \rangle_0$ on $\mathfrak{k}$ invariant under the adjoint action of $K$ on $\mathfrak{k}$, and consider the operator
$$
\mathbf{P}^* \colon d \Omega^3 \oplus \Omega^1(\ad P) \to \Omega^0(TM) \oplus \Omega^0(\ad P)
$$
introduced in Lemma \ref{lem:Q0*op}. For $\dot \sigma \in H^4(M,\RR)$, we denote by
$$
\rho_{\dot\sigma} \in \Omega^4
$$
the unique $\varphi_0$-harmonic differential form with cohomology class $\dot \sigma$. Now, for $\dot \sigma$ in a small ball $B \subset H^4(M,\RR)$ around the trivial class and  $(\alpha,\xi,\phi,\varrho,a)$ in a sufficiently small neighborhood $U \subset Z$ of the point $\mathbf{0} : = (0,0,0,0,0) \in Z$, the formulae
$$
e^{-4\phi}\psi = \psi_0 + d\varrho + \rho_{\dot \sigma}, \qquad \theta = \theta_0 + a
$$
define a connection $\theta$ on $P$ and a $\rG_2$-structure $\varphi$ on $M$ with $*_\varphi \varphi = \psi$ (with respect to the fixed orientation given by $\varphi_0$). Consider the operator $\cL: \R\times B \times U\rightarrow W$ defined by
\begin{equation}\label{eq: operator LCPY}
\cL(\varepsilon,\dot \sigma,\alpha,\xi,\phi,\varrho,a)=\left(\begin{array}{c}
       \mathbf{P}^*(d\varrho,a)\\
       dH_{\varphi,\phi} - \varepsilon\langle F_\theta \wedge F_\theta \rangle + dd^{*_\varphi}(\alpha \wedge \varphi)\\
       F_\theta \wedge \psi + d_\theta^{*_\varphi} \xi
    \end{array}\right), 
\end{equation}
where $H_{\varphi,\phi} := \frac{7}{6}\tau_0\varphi - 4d\phi \iprod\psi - *d \varphi$. The proof of the following lemma is straightforward from the calculations in Section \ref{sec:largevolume7dcomplex}.

\begin{lemma}
\label{lemma:linearisationcL}
For $\varepsilon = 0$ and $\dot \sigma = 0$, the linearization of \eqref{eq: operator LCPY} at $\textbf{0} \in U$ is $D_{\mathbf{0}}\cL: Z\rightarrow W$ given by
    \begin{equation}\label{eq: linearization L}
     D_{\mathbf{0}}\cL = \mathbf{L} \circ 
\left(\begin{array}{cc}
d \oplus \Id & 0 \\
0 & \Id \oplus d \oplus \Id
\end{array}\right)
= \left(\begin{array}{cc}
0 & \mathbf{P}^*\\
\mathbf{Q}^* &  \mathbf{D} 
\end{array}\right) \circ 
\left(\begin{array}{cc}
d \oplus \Id & \\
0 &  \Id \oplus d \oplus \Id
\end{array}\right),
    \end{equation}
where we use the block decomposition in Proposition \ref{prop:L}.
\end{lemma}

We are ready to prove our main result:

\begin{theorem}\label{thm:existence}

Let $M$ be a compact seven-dimensional manifold with $b_1(M) = 0$, endowed with a torsion-free $\rG_2$-structure $\varphi_0$. Let $P$ be a principal $K$-bundle $P$ over $M$ with vanishing first Pontryagin class (see \eqref{eq:Anomallycohom}), endowed with an acyclic $\rG_2$-instanton $\theta_0$ with respect to $\varphi_0$. Then, there exists $r_0 \gg 0$, a small neighborhood $V \subset H^4(M,\mathbb{R})$ of $[\psi_0]$, and a smooth family
$$
]r_0,+\infty[ \times V \ni \kappa = (r,\sigma) \to (\varphi_\kappa,\theta_\kappa,\phi_\kappa)
$$
of solutions of the heterotic $\rG_2$ system satisfying
$$
\lambda_\kappa
 = \frac{7}{12}\tau_0(\kappa) \in \RR, \qquad
\tau_1(\kappa) = d\phi_\kappa, \qquad  [e^{-4\phi_\kappa}\psi_\kappa] = r^{4}\sigma \in H^4(M,\RR).
$$
Moreover, $(r^{-3}\varphi_\kappa,\theta_\kappa,\phi_\kappa)$ converges uniformly to $(\varphi_0,\theta_0,0)$ when $r \to +\infty$ and $\sigma \to [\psi_0]$.
\end{theorem}

\begin{proof}
We consider Sobolev completions with respect to the fixed background metrics $g_0$ and $\langle,\rangle_0$:
\begin{align*}
Z_k & = (d^{*_0}\Omega^2 \oplus \Omega^7(\ad P) \oplus  \Omega^0_0 \oplus d^{*_0} \Omega^4 \oplus \Omega^1(\ad P))_{L^2_k} \\
W_k & =  \Omega^0(TM)_{L^2_{k-2}} \oplus \Omega^0(\ad P)_{L^2_{k-1}}  \oplus d\Omega^3_{L^2_{k-3}} \oplus \Omega^6(\ad P)_{L^2_{k-1}}.
\end{align*}
For $k$ sufficiently large, $\cL$ induces a $C^1$-map
$$
\cL: \R\times B \times U_k\rightarrow W_k,
$$
for $U_k$ a small neighborhood of $\mathbf{0} \in Z_k$. Using that $\theta_0$ is acyclic and Lemma \ref{lem:quasiiso}, it follows that the operator $\mathbf{L}$ in \eqref{eq: linearization L} is an isomorphism. Furthermore,
$$
d \colon d^{*_0} \Omega^{k+1} \to d\Omega^k 
$$
is an isomorphism, and hence, by Lemma \ref{lemma:linearisationcL}, for $\varepsilon = 0$ and $\dot \sigma = 0$, the linearization of $\cL$ at $\textbf{0} \in U_k$ is an isomorphism. 

Applying now the implicit function theorem in Banach spaces, there exists $\varepsilon_0 > 0$, a small neighborhood $V \subset H^4(M,\mathbb{R})$ of $[\psi_0]$, and a smooth map
$$
]0,\varepsilon_0[ \times V \ni \kappa = (\varepsilon, \sigma) \to u_\kappa := (\alpha_\kappa,\xi_\kappa,\phi_\kappa,
\varrho_\kappa,\theta_\kappa) \in U_k
$$
such that
$$
\cL(\kappa,u_\kappa) = 0
$$
and as $\kappa \to (0,[\psi_0])$ we have strong convergence $u_\kappa \to (0,0,0,0,\theta_0)$ in $Z_k$.

By Lemma \ref{lem:elliptic}, standard elliptic bootstrapping shows that $\alpha_\kappa,\xi_\kappa,\phi_\kappa,
\varrho_\kappa,\theta_\kappa$ are of class $C^\infty$. Therefore, the tuple $u_\kappa$ determines a solution $(\alpha_\kappa,\xi_\kappa,\phi_\kappa,
\varphi_\kappa,\theta_\kappa)$ of the heterotic $\rG_2$-monopole $\varepsilon$-system \eqref{eq:heteroticG2epsilonmonopole} with
$$
[e^{-4\phi_\kappa}\psi_\kappa] = \sigma \in H^4(M,\RR),
$$
and, applying Lemma \ref{lm:G2-monopole}, we have $d_{\theta_\kappa}\xi_\kappa = 0$ for $\kappa$. Furthermore, 
$$
(\xi_\kappa,\alpha_\kappa,\phi_\kappa,
\varphi_\kappa,\theta_\kappa) \to (0,0,0,\varphi_0,\theta_0)
$$ 
uniformly in $C^m$ for all $m\geqslant 0$, as $\kappa \to (0,[\psi_0])$.  

Consider now the family of linear differential operators
$$
\mathbb{T}_\kappa \colon d^{*_0}\Omega^2 \to d\Omega^2 \colon \upsilon \mapsto    \mathbf{Q}_{\varphi_\kappa}(d*_{\kappa}\mathbf{P}_{\varphi_\kappa}(\upsilon^{\sharp_\kappa})).
$$
Applying Proposition \ref{prop:monopolerigidityPCY}, we have that $\mathbb{T}_\kappa (\alpha_\kappa) = 0$ for all $\kappa$. It is not difficult to see that $\mathbb{T}_\kappa$ is an elliptic operator for all $\kappa$ and, since the family $u_\kappa$ is $C^\infty$ in $\kappa$, we have continuity of the family $\mathbb{T}_\kappa$. Uniform convergence to $(0,\varphi_0,\theta_0)$ in the limit $\kappa \to (0,[\psi_0])$ implies
$$
\lim_{\kappa \to 0} \mathbb{T}_\kappa = \mathbb{T}_{0} := \mathbf{Q}_0 d*_0\mathbf{P}_0 = - \mathbf{Q}_0\mathbf{Q}_0^*d,
$$
where the last equality follows from Lemma \ref{lem:Q0*op}. Elements in the kernel of $\mathbb{T}_{0}$ are harmonic one-forms and therefore vanish identically since $b_1(M)= 0$ (see the proof of Lemma \ref{lem:quasiiso}). By upper semicontinuty of the kernel of a continuous family of elliptic differential operators we must have $\ker \mathbb{T}_\kappa = \{0\}$ for $\kappa$ sufficiently close to  $(0,[\psi_0])$. Consequently, $\alpha_\kappa = 0$ and  $(\varphi_\kappa,\theta_\kappa,\phi_\kappa)$ is a solution of the $\varepsilon$-system \eqref{eq:heteroticG2epsilon}. The family $(r^3\varphi_\kappa,\theta_\kappa,\phi_\kappa)$ is therefore a solution of the heterotic $\rG_2$ system \eqref{eq:heteroticG2} with 
$$
\lambda=\frac{7}{12}\tau_0(\kappa)
$$
and satisfying the statement of the theorem for $r = \varepsilon^{-1/2}$.
\end{proof}

As an upshot of our main result, we next apply Theorem \ref{theorem:problem1} to obtain \emph{higher rank} instantons for the family of coclosed $\rG_2$-structures $\varphi_\kappa$ in Theorem \ref{thm:existence}. Consider the family of solutions $(\varphi_\kappa,\theta_\kappa,\phi_\kappa)$ of the heterotic $\rG_2$ system provided by Theorem \ref{thm:existence0}. Consider the orthogonal bundle $(TM \oplus \ad P,\langle,\rangle^0_\kappa)$ as in Theorem \ref{theorem:problem1}, endowed with the family of orthogonal connections $D_\kappa$ defined explicitly by \eqref{eq:connectionDexp}. The following result is a direct consequence of Theorem \ref{theorem:problem1}.

\begin{corollary}
\label{cor:coupledG2}

Let $(\varphi_\kappa,\theta_\kappa,\phi_\kappa)$ be the family of solutions of the heterotic $\rG_2$ system given by Theorem \ref{thm:existence0}. Then, the orthogonal connection $D_\kappa$ on $(T \oplus \ad P,\langle,\rangle^0_\kappa)$ defined in \eqref{eq:connectionDexp} is an instanton with respect to $\varphi_\kappa$, that is,
$$
F_{D_\kappa} \wedge \psi_\kappa = 0.
$$
\end{corollary}

\subsection{Examples with non-zero torsion via associatives}\label{sec:examples}

In this section we describe some qualitative properties of the solutions of the heterotic $\rG_2$ system produced in Theorem \ref{thm:existence}, in the case that the bundle $P$ is taken to be the fibred product of two instanton bundles with the same first Pontryagin class (cf. Remark \ref{rem:physics system}). In particular, we will provide sufficient conditions for our large volume solutions to have non-vanishing torsion, and present an explicit example following \cite{Walpuski2013}. 

Let $M$ be a compact seven-dimensional manifold $M$ with $b_1(M) = 0$, endowed with a torsion-free $\rG_2$-structure $\varphi_0$. Let $K_0$ and $K_1$ be compact Lie groups. We fix positive-definite symmetric bilinear forms $\langle , \rangle_j$ on their Lie algebras $\mathfrak{k}_j$, invariant under the corresponding adjoint actions. We take $K = K_0 \times K_1$ and consider the bilinear form
$$
\langle,\rangle = \langle,\rangle_0 - \langle,\rangle_1
$$ 
on $\mathfrak{k} = \mathfrak{k}_0 \oplus \mathfrak{k}_1$. Let $P_j$ be principal $K_j$-bundles over $M$ with 
$$
p_1(P_0) = p_1(P_1),
$$
where $p_1(P_j)$ is defined with respect to $\langle,\rangle_j$. Then, the principal $K$-bundle $P$ over $M$ defined by the fibred product, $P = P_0 \times_M P_1$, has vanishing first Pontryagin class with respect to $\langle,\rangle$. Assume that $P_j$ is endowed with an acyclic $\rG_2$-instanton $\theta^j$ with respect to $\varphi_0$, and set $\theta_0 = \theta^0 \times \theta^1$. Then, Theorem \ref{thm:existence} applies, and we obtain a smooth family $(\varphi_\kappa,\theta_\kappa,\phi_\kappa)$ of solutions of the heterotic $\rG_2$ system parametrized by  
$$
]r_0,+\infty[ \times V \subset \mathbb{R} \times H^4(M,\RR),
$$
such that $(r^{-3}\varphi_\kappa,\theta_\kappa,\phi_\kappa)$ is the unique solution of the $\varepsilon = 1/r^2$ system nearby $(\varphi_0,\theta_0,0)$. As we will see in the next example, a non-generic choice of pair of instantons $(\theta^0,\theta^1)$ may produce a torsion-free $\rG_2$-structure $\varphi_\kappa$ after the deformation. This phenomenon has already been observed in \cite{GMthesis2024}, for solutions of the Hull-Strominger system in dimension six.

\begin{example}\label{example:diagonal}
Take the diagonal ansatz
$$
K_0 = K_1, \qquad \langle,\rangle_0 = \langle,\rangle_1, \qquad P_0 = P_1, \qquad \theta^0 = \theta^1,
$$
it follows by local uniqueness and Corollary \ref{lem:Walp} that $\varphi_\kappa$ remains torsion-free and the deformed instanton $\theta_\kappa = \tilde \theta_\kappa \times \tilde \theta_\kappa$, where $\tilde \theta_\kappa$ is the unique $\rG_2$-instanton with respect to $\varphi_\kappa$ obtained by deformation of $\theta^0$ (see \cite[Proposition 2.17]{Walpuski2012a}). Key to this non-generic behaviour is that $(\varphi_0,\theta^0 \times \theta^0,0)$ is a solution of the heterotic $\rG_2$ system, for the given choice of $\langle , \rangle$, reminiscent of the \emph{standard embedding solutions} in the physics literature (cf. Remark \ref{rem:physics system})

\end{example}

It is natural to expect that generic choices of instantons, $\theta^0$ and $\theta^1$, will produce solutions with non-vanishing torsion by the deformation argument in Theorem \ref{thm:existence}. Motivated by the previous example, we give next a sufficient criterion for our main result to produce solutions with non-vanishing torsion.

\begin{lemma}\label{lem:torsion}
    Let $M$ be a compact seven-dimensional manifold $M$ with $b_1(M) = 0$, endowed with a torsion-free $\rG_2$-structure $\varphi_0$. Let $P$ be a principal $K$-bundle over $M$ with vanishing first Pontryagin class, endowed with an acyclic $\rG_2$-instanton $\theta_0$ with respect to $\varphi_0$. Assume that
    $$
    0 \neq \langle F_{\theta_0} \wedge F_{\theta_0} \rangle \in \Omega^4.
    $$
    Then, for $r \gg 1$ and $\sigma$ sufficiently close to $[\psi_0]$, the family $(\varphi_\kappa,\theta_\kappa,\phi_\kappa)$ of solutions of the heterotic $\rG_2$ system given by Theorem \ref{thm:existence} has non-vanishing torsion $H_{\varphi_\kappa} \neq 0$.
\end{lemma}

\begin{proof}

By Theorem \ref{thm:existence}, $(r^{-3}\varphi_\kappa,\theta_\kappa,\phi_\kappa)$ converges uniformly to $(\varphi_0,\theta_0,0)$ when $r \to +\infty$ and $\sigma \to [\psi_0]$. Consequently, for $r \gg 1$ and $\sigma \sim [\psi_0]$ one has
$$
    \langle F_{\theta_\kappa} \wedge F_{\theta_\kappa} \rangle \sim \langle F_{\theta_0} \wedge F_{\theta_0} \rangle \neq 0,
$$
and therefore $H_{\varphi_\kappa} \neq 0$ by the last equation in \eqref{eq:heteroticG2}.
\end{proof}

Combining Lemma \ref{lem:torsion} with the previous discussion, to construct examples with non-vanishing torsion using Theorem \ref{thm:existence}, it suffices to find a pair of acyclic $\rG_2$-instantons $\theta^0$ and $\theta^1$ on a torsion-free $\rG_2$-manifold $(M,\varphi_0)$ with $b_1(M) = 0$, with different Yang-Mills density profiles
\begin{equation}\label{eq:YMd}
|F_{\theta^0}|^2_{\varphi_0} \neq |F_{\theta^1}|^2_{\varphi_0} \in C^\infty(M,\RR),
\end{equation}
since, with the previous notation, we have
$$
\langle F_{\theta_0} \wedge F_{\theta_0} \rangle \wedge \varphi_0 = -  |F_{\theta_0}|^2_{\varphi_0}\Vol_{\varphi_0} = - \left(|F_{\theta^0}|^2_{\varphi_0} - |F_{\theta^1}|^2_{\varphi_0} \right) \Vol_{\varphi_0}.
$$
Here, $|F_{\theta^j}|^2_{\varphi_0}$ is calculated using the positive-definite symmetric pairing $\langle , \rangle_j$ in the Lie algebra of structure group $K_j$ of the corresponding principal bundle. This situation is obviously generic. 

To find examples which satisfy condition \eqref{eq:YMd}, we recall that $\rG_2$-instantons often concentrate their Yang-Mills density on a cycle of associative submanifolds \cite{Tao2004,Tian2000}
$$
S \subset M.
$$
We provide next a concrete example on a $\rG_2$-manifold arising from Joyce's generalised Kummer construction, following Walpuski \cite{Walpuski2013}. We expect that many more explicit examples of this form can be constructed, using recent existence results for $\rG_2$-instantons on compact $\rG_2$-holonomy manifolds (see e.g.~\cite{Menet2021,Platt,SaEarp2015b,Walpuski2013,Walpuski2016}).

Consider the seven-dimensional torus $T^7$ endowed with a flat $\rG_2$-structure $\varphi_0$ and let $\Gamma$ be a finite group of diffeomorphisms of $T^7$ preserving $\varphi_0$. Then $Y_0:={T^7}/\Gamma$ is a flat $\rG_2$--orbifold. Following \cite{Walpuski2013}, we assume that each connected component $S_j$ of the singular set $S$ of $Y_0$ has a
neighbourhood modelled on 
$$
(T^3\times \C^2/G_j)/H_j.
$$
Here $G_j$ is a non-trivial finite subgroup of $\SU(2)$ and $H_j$ is a finite group acting by isometries on $T^3$ as well as on $\C^2/G_j$. Moreover, the
action of $H_j$ on $T^3=\R^3/\Z^3$ is induced by a free affine action on $\R^3$ normalising the action of $\Z^3$. Suppose we are given \emph{resolution data} $\mathbf{r}=\{(X_j,\rho_j)\}$ for $Y_0$, that is, for each $j$, 
\begin{itemize}
    \item an ALE space $X_j$ asymptotic to $\C^2/G_j$,
    \item an isometric action $\rho_j$ of $H_j$ on $X_j$ which is asymptotic to the action of $H_j$ on $\C^2/G_j$.
\end{itemize}
Then using Joyce's generalised Kummer construction~\cite{Joyce1996b} we can resolve the singularities in $Y_0$ and produce a compact $7$--manifold $Y$ together with a family of torsion-free $\rG_2$--structures $(\varphi_t)_{t\in(0,T)}$. In this setup, Walpuski constructs $\rG_2$--instantons over $(Y,\varphi_t)$, given the following \emph{gluing data} $\mathbf{g}$ compatible with the resolution data $\mathbf{r}$ for $Y_0$:
\begin{itemize}
\item a $G$--bundle $E_0$ over $Y_0$ together with an acyclic flat connection $\theta_F$ and
\item for each $j$, a $G$--bundle $E_j$ over $X_j$ together with a
  framed infinitesimally rigid ASD instanton $A_j$.
\end{itemize}
The gluing data has various auxiliary data satisfying a number of compatibility conditions, which are not relevant for the present discussion. Here we take $G$ to be a compact connected semi-simple Lie group, endowed with minus the Killing form $\langle,\rangle_{\mathfrak{g}}$ on its Lie algebra $\mathfrak{g}$.

\begin{theorem}[\cite{Walpuski2013}]\label{thm:Walp}

  Let $(Y_0,\Gamma,\mathbf{r},\mathbf{g})$ be as above. Then, there is a
  constant $T'\in(0,T)$ and a $G$--bundle $E$ over $Y$ as well as for
  each $t\in(0,T')$ a connection $A_t$ on $E$ that is an acyclic
  $\rG_2$--instanton over $(Y,\varphi_t)$.  Moreover, the adjoint bundle
  $\ad E$ associated with $E$ has first Pontryagin class
  \begin{align}\label{eq:p1}
    p_1(\ad E)&=-\sum_j k_j\,\operatorname{PD}[S_j]\quad\text{with }
    k_j:=\frac{1}{8\pi^2}\int_{X_j} |F_{A_j}|^2.
  \end{align}
  Here $[S_j]\in H_3(Y,\Q)$ is the rational homology class arising from $S_j$ (see \cite[Remark 4.7]{Walpuski2013}).

\end{theorem}

We note that, by \cite[Remark 4.7]{Walpuski2013}, we can choose a (generic) associative submanifold $C_j \cong T^3 \subset Y$ in the gluing region such that
$$
[S_j] = \frac{1}{|H_j|}[C_j] \in H_3(Y,\Q).
$$
For a choice of associative $C'_j \subset Y$ locally invariant by the $H_j$-action, one has instead an equality $[S_j] = [C'_j]$.

A sufficient criterion for Theorem \ref{thm:existence} to produce solutions with non-vanishing torsion, in the present setup, is provided by our following result.

\begin{proposition}\label{prop:Srelation}

Let $(Y_0,\Gamma,\mathbf{r})$ be as above. Assume that there exists two different sets, $S^0 = \{S_1,\ldots S_l\}$ and $S^1 = \{S_{l+1},\ldots S_m\}$, of connected components of the singular $S \subset Y_0$, satisfying a relation in the homology of the resolution $Y$:
\begin{equation}\label{eq:homologyrel}
\sum_{j=1}^l p_j [S_j] - \sum_{s=l+1}^m q_s [S_s] = 0 \in H_3(Y,\mathbb{Q}),
\end{equation}
for positive rational constants $p_j, q_s > 0$. Assume further that there is a pair of gluing data $\mathbf{g}^k$, with $k=0,1$, such that $A_j^k$ is the trivial connection, in the trivial product bundle, for any $S_j$ such that $S_j \notin S^k$, and
$$
p_j = \frac{1}{8\pi^2}\int_{X_j} |F_{A_j^0}|^2, \qquad q_s =\frac{1}{8\pi^2}\int_{X_s} |F_{A_s^1}|^2.
$$
Then, by application of Theorem \ref{thm:existence}, there exists $0 < T'' \leqslant T'$ such that any element in the family of torsion-free $\rG_2$--structures $(\varphi_t)_{t\in(0,T'')}$ admits a family of solutions of the heterotic $\rG_2$-system with non-zero torsion, with principal bundle and pairing given by
$$
P = E^0 \times_Y E^1, \qquad \langle , \rangle  = - \tr_{\mathfrak{g}^0} + \tr_{\mathfrak{g}^1},
$$
where $\tr_{\mathfrak{g}^k}$ denotes the Killing form in the Lie algebra $\mathfrak{g}^k$ of the structure group $G^j$ of $E^j$.
    
\end{proposition}

\begin{proof}

Consider the family of $\rG_2$-instantons $A_t^k$ on $(\varphi_t)_{t\in(0,T')}$, given by application of Theorem \ref{thm:Walp}. Take
$$
\theta_t = A_t^0 \times A_t^1
$$
the induced $\rG_2$-instanton on  $P = E^0 \times_Y E^1$ with respect to $\varphi_t$. By hypothesis, with respect to the pairing $ -\tr_{\mathfrak{g}^0} + \tr_{\mathfrak{g}^1}$, we have
$$
\frac{1}{8\pi^2}p_1(P) = p_1(\ad E^0) - p_1(\ad E^1) =  -\sum_{j=1}^l p_j\,\mathrm{PD}[S_j] +\sum_{s = l+1}^m q_s\,\mathrm{PD}[S_s] = 0 \in H^4(M,\RR).
$$
By the proof of Theorem \ref{thm:Walp} (see \cite[Proposition 8.1]{Walpuski2013}), the Yang-Mills density $|F_{A^k_{t}}|^2_{g_t}$ is concentrated on $S^k$ for sufficiently small $t \in (0,T')$. Since $S^0 \neq S^1$, it follows that there exists $0 < T'' \leqslant T'$ such that 
$$
|F_{A^0_{t}}|^2_{\varphi_t}   \neq |F_{A^1_{t}}|^2_{\varphi_t}  \in C^\infty(Y),
$$
and hence $0 \neq \langle F_{\theta_t} \wedge F_{\theta_t} \rangle \in \Omega^4(Y)$, since
$$
\langle F_{\theta_t} \wedge F_{\theta_t} \rangle \wedge \varphi_t = - \left(|F_{A^0_{t}}|^2_{\varphi_t} - |F_{A^1_{t}}|^2_{\varphi_t} \right) \Vol_{\varphi_t} \neq 0,
$$
and Lemma \ref{lem:torsion} applies.

\end{proof}

To finish, we discuss a concrete example where Proposition \ref{prop:Srelation} applies.
  
\begin{example}\label{example:Kummer}

Consider the torus $T^7 = \mathbb{R}^7/\mathbb{Z}^7$ endowed with the flat $\rG_2$-structure
$$
\tilde \varphi_0 := dx^{123} + dx^{145} + dx^{167}+ dx^{246}- dx^{257}-dx^{347}- dx^{356}.
$$
Here $dx^{ijk}$ is a shorthand for $d x^i\wedge dx^j \wedge
dx^k$ and $x_1,\ldots,x_7$ are standard coordinates on $\mathbb{R}^7$. Note that, in this example, we use the notation of \cite{Walpuski2013} for the $\rG_2$ three-form, which differs from \eqref{eq:standard:g2:app} by a permutation in the coordinates. Consider the flat $\rG_2$-orbifold $Y_0 = T^7/(\Gamma \times A)$ of \cite[Section 9]{Walpuski2013}, where $\Gamma \cong \mathbb{Z}^3_2$ is generated by $\alpha,\beta, \gamma \in\Diff(T^7)$, defined by
\begin{align*}
  \alpha(x_1,\ldots,x_7)&:=
  \big(x_1,x_2,x_3,-x_4,-x_5,-x_6,-x_7\big), \\
  \beta(x_1,\ldots,x_7)&:=
  \big(x_1,-x_2,-x_3,x_4,x_5,\tfrac12-x_6,-x_7\big),  \\
\gamma(x_1,\ldots,x_7)&:=
  \big(-x_1,x_2,-x_3,x_4,-x_5,x_6,\tfrac12-x_7\big),
\end{align*}
and $A \cong \mathbb{Z}^2_2$ is generated by $\sigma_2,\sigma_3\in\Diff(T^7)$, defined by
\begin{align*}
  \sigma_2(x_1,\ldots,x_7)&:=
  \big(x_1,\tfrac12+x_2,x_3,\tfrac12+x_4,x_5,x_6,x_7\big), \\
  \sigma_3(x_1,\ldots,x_7)&:=
\big(\tfrac12+x_1,x_2,x_3,x_4,\tfrac12+x_5,\tfrac12+x_6,x_7\big).
\end{align*}
To describe the singular set $S$ of $Y_0$, we denote by $\tau_j$ translation by $1$ on $x_j$. Then, $S$ has one component $S^1 \cong T^3$, fixed by $\alpha$, and six components which are copies of $T^3/\mathbb{Z}_2$: $S_2, S_3$, $S_4$, $S_5$, $S_6$, $S_7$ fixed by $\beta$, $\tau_3 \beta$, $\gamma$, $\tau_3 \gamma$, $\tau_5 \gamma$, and $\tau_3 \tau_5 \gamma$, respectively. More explicitly, the different components are given by the $\Gamma \times A$-orbits of the following sets
\begin{align*}
  \tilde S_1 &:= \Big{\{} x_4,x_5,x_6,x_7 \in \{0,\tfrac{1}{2}\}\Big{\}},\\
  \tilde S_2 &:= \Big{\{} x_2 = x_3 = x_7 = 0, x_6 = \tfrac14 \Big{\}},\\
  \tilde S_3 &:= \Big{\{} x_2 = x_7 = 0, x_3 = \tfrac12, x_6 = \tfrac14 \Big{\}},\\
  \tilde S_4 &:= \Big{\{} x_1 = x_3 = x_5 = 0, x_7 = \tfrac14 \Big{\}},\\
  \tilde S_5 &:= \Big{\{} x_1 = x_5 = 0, x_3 = \tfrac12, x_7 = \tfrac14 \Big{\}},\\
  \tilde S_6 &:= \Big{\{} x_1 = x_3 = 0, x_5 = \tfrac12, x_7 = \tfrac14 \Big{\}},\\
  \tilde S_7 &:= \Big{\{}x_1 = 0, x_3 = x_5 = \tfrac12, x_7 = \tfrac14 \Big{\}}.
\end{align*}
All the components have $G_j = \mathbb{Z}_2$, $S^1$ has transverse model $T^3 \times \mathbb{C}^2/\mathbb{Z}^2$, while the rest have transverse model $(T^3 \times \mathbb{C}^2/\mathbb{Z}^2)/\mathbb{Z}^2$. We claim that, for any resolution data, we have
$$
[S_2] = [S_3], \qquad [S_4] = [S_5], \qquad  [S_6] = [S_7], \qquad \textrm{ in } H_3(Y,\mathbb{Q}),
$$
and hence the hypothesis \eqref{eq:homologyrel} of Proposition \ref{prop:Srelation} holds for $S^0 = \{S_2, S_4, S_6\}$ and $S^1 = \{S_3, S_5, S_7\}$, with all the coefficients equal $p_j = q_s = \tfrac{1}{2}$:
$$
\frac{1}{2}\left([S_2] + [S_4] + [S_6]\right) - \frac{1}{2}\left([S_3] + [S_5] + [S_7]\right) = 0 \in H_3(Y,\mathbb{Q}).
$$
To see this, note that the translation $x_3 \to x_3 + \tfrac{1}{2}$ descends to an isometry of $(Y_0,\tilde \varphi_0)$, which exchanges $S_2 \leftrightarrow S_3$, $S_4 \leftrightarrow S_7$, and $S_6 \leftrightarrow S_7$. Choose a small $\delta > 0$, and consider the one-parameter family $T_s \cong T^3/\mathbb{Z}_2$ in $Y_0$ defined by the image of
$$
\tilde T_s := \Big{\{} x_3 = s, x_2 = x_7 = 0, x_6 = \tfrac14 \Big{\}} \subset T^7,
$$
for $\delta \leq s \leq \tfrac{1}{2} - \delta$. It is not difficult to see that this family does not meet the singular set. Each $T_s$ is a parallel copy of $S_2$, which converges to $S_2$ as $\delta \to 0$ and to $S_3$ as $\delta \to \tfrac{1}{2}$. By the definition of $[S_j] \in H_3(Y,\mathbb{Q})$ in \cite[Remark 4.7]{Walpuski2013}, we have 
$$
[S_2] = [T_\delta], \qquad [S_3] = [T_{\tfrac{1}{2}-\delta}], \qquad \textrm{ for } \delta \ll 1.
$$
Since the $T_s$ define an homotopy in the complement of the singular set,  this gives $[S_2] = [S_3] \in H_3(Y,\mathbb{Q})$. The argument for the other two pairs of classes is similar and is left to the reader.

We choose resolution data so that the generator of $H_j$ acts by $-1$ on $H^2(X_j)$ for $j=2,3$ and trivially for $j = 4, \ldots, 7$, and denote the corresponding resolution by $(Y,\varphi_t)$. We will make two choices of gluing data $\mathbf{g}^0$ and $\mathbf{g}^1$ compatible with this resolution data, and hence inducing a pair of $\rG_2$-instantons on $(Y,\varphi_t)$ for small $t$. Denote by 
$$
V:=\langle a,b,c \,|\, a^2=b^2=c^2=1, ab=c\rangle \cong \Z_2^2
$$ 
the Klein four-group. We can regard $V$ as a subgroup of $\operatorname{SO}(3)$, setting
$$
a=\mathrm{diag}(1,-1,-1), \qquad b=\mathrm{diag}(-1,1,-1), \qquad c=\mathrm{diag}(-1,-1,1).
$$
We define $\rho^0, \rho^1 \colon \pi_1(Y_0) \to V \subset \operatorname{SO}(3)$ by
\begin{align*}
\rho^0 & \colon \beta, \gamma, \tau_3 \to b, \quad \sigma_3 \to a, \quad \alpha, \sigma_2, \tau_i \to 1 \; (i \neq 3),\\
\rho^1 & \colon \tau_3 \to b, \quad \sigma_3 \to a, \alpha, \beta, \gamma, \sigma_2, \tau_i \to 1 \; (i \neq 3).
\end{align*}
The corresponding flat connections are acyclic by application of \cite[Proposition 9.2]{Walpuski2013}: $\sigma_3$ and $\tau_3$ act trivially on $\mathbb{R}^7$ and hence their images $a$ and $b$ have no common fixed vector in $\mathfrak{so}(3)$. The monodromy of $\rho^0$ around $S_j$ is non-trivial precisely for $S_j \in  S^0$, while that $\rho^1$ is non-trivial precisely for $S_j \in  S^1$. At these components with non-trivial monodromy, we glue the rigid ASD  instanton $A_{0,1}$ on the Eguchi-Hanson space constructed in \cite[Proposition 5.15]{Walpuski2013}, with energy
$$
\frac{1}{8\pi^2}\int_{X_j}|F_{A_{0,1}}|^2 \Vol = \frac{1}{2}.
$$
With these choices, $\mathbf{g}^0$ and $\mathbf{g}^1$ are compatible with the fixed resolution data and, by application of Theorem \ref{thm:Walp}, for small $t$ we obtain acyclic $\rG_2$-instantons $A^0_t$, $A_t^1$ on $\operatorname{SO}(3)$-bundles $E^0$, $E^1$, over the compact $\rG_2$-manifold $(Y,\varphi_t)$, with
$$
p_1(E^0) = - 4\pi^2\operatorname{PD}([S_2] + [S_3] + [S_6]) = - 4\pi^2\operatorname{PD}([S_3] + [S_5] + [S_7]) = p_1(E^1).
$$
By Proposition \ref{prop:Srelation}, for small $t$ Theorem \ref{thm:existence} produces a family of solutions of the heterotic $\rG_2$-system on $Y$, parametrised by an open subset of $\mathbb{R} \times H^4(Y,\RR)$, with structure group $\operatorname{SO}(3) \times \operatorname{SO}(3)$, pairing $\langle, \rangle$ of signature $(3,3)$, and non-vanishing torsion.

\end{example}

\printbibliography
\end{document}